%% file: Cocycle_Deformed_qpb.tex
\documentclass[12pt,a4paper,reqno]{amsart}

\allowdisplaybreaks

\newcommand{\zero}[1]{{#1}_{\scriptscriptstyle{(0)}}}
\newcommand{\one}[1]{{#1}_{\scriptscriptstyle{(1)}}}
\newcommand{\two}[1]{{#1}_{\scriptscriptstyle{(2)}}}

\newcommand{\three}[1]{{#1}_{\scriptscriptstyle{(3)}}}
\newcommand{\four}[1]{{#1}_{\scriptscriptstyle{(4)}}}

\newcommand{\mone}[1]{{#1}_{\scriptscriptstyle{(-1)}}}

\newcommand{\ot}{\otimes}
\newcommand{\bbC}{\mathbb{C}}

\newcommand{\id}{\mathrm{id} }

\newcommand{\AuthorOne}{Bappa Ghosh}%
\newcommand{\AuthorTwo}{Jyotishman Bhowmick}

\newcommand{\AuthorOneAddr}{%
Stat-Math Unit, Indian Statistical Institute, Kolkata, India 700108
}%
\newcommand{\AuthorTwoEmail}{jyotishmanb@gmail.com}
\newcommand{\AuthorOneEmail}{%
bappa0697@gmail.com
}%
\newcommand{\Keywords}{quantum groups, noncommutative geometry,
complex geometry.
}

\newcommand{\pdfTitle}{PDF Title}
\newcommand{\pdfAuthor}{PDF Author(s)}
\newcommand{\pdfSubject}{PDF Subject}
\newcommand{\pdfKeywords}{\Keywords}
\newcommand{\pdfCreator}{Write a creator name (e.g. MikTeX)}
\newcommand{\pdfCreationDate}{\today}
\newcommand{\pdfColorLink}{true}
\newcommand{\pdfLinkColor}{blue}
\newcommand{\pdfUrlColor}{blue}
\newcommand{\pdfCiteColor}{blue}

\input{qmod}

\input{preamble1}
\begin{document}

\title[Cocycle deformations of quantum principal bundles]{Cocycle deformations of quantum principal bundles}

\author[J. Bhowmick]{\AuthorTwo}
\author[B. Ghosh]{\AuthorOne} 
\author[A. Rahaman]{Atibur Rahaman}
\author[S. Shit]{Sayan Shit}
\address{\AuthorOneAddr}
\email{\AuthorTwoEmail}
\address{\AuthorOneAddr}
\email{\AuthorOneEmail}
\address{\AuthorOneAddr}
\email{atibur.rahamann@gmail.com}
\address{\AuthorOneAddr}
\email{shitsayan01@gmail.com}

\begin{abstract}
  We show that quantum principal bundles (for a nonuniversal calculus) can be deformed to new quantum principal bundles in the presence of $2$-cocycles on the structure group as well as external symmetries, thus generalizing the results of \cite{TwistPAschieriMain} for the universal calculus. Furthermore, strong connections as well as covariant derivatives on the associated bundles induced by strong connections can  be deformed. It is also proved that the covariant derivative associated to deformed strong principal connection and the cocycle deformation of the covariant derivative associated to the untwisted strong principal connection are related by certain natural isomorphisms.
\end{abstract}
\maketitle

\section{Introduction}
  \label{sec:intro}

  The study of quantum principal bundles was initiated by Brzezi\'nski and Majid (\cite{qgpgauge})
  and independently by {{\DJ}ur{\dj}evi\'c} (\cite{durdevic1}). It was later shown (\cite{hajacstrong}) that quantum principal bundles for the universal calculus are nothing but Hopf-Galois extensions. Thus, the extensive algebraic machinery of Hopf-Galois extensions and their generalizations (see \cite{montgomeryhopfgalois} for a comprehensive account) became available to study the noncommutative geometric aspects of quantum principal bundles.

The theory of cocycle deformations is a recipe to produce new examples of Hopf-algebras and  comodule algebras from old ones. Concretely, given a Hopf-algebra $H$, a right $H$-comodule algebra $A$ and a $2$-cocycle on $H,$ we have a new Hopf-algebra $H_\gamma$ and a right $H_\gamma$-comodule algebra $A_\gamma.$ It is well-known that the cocycle $\gamma$ deforms an $H$-bicovariant differential calculus $(\Omega^1(H), \dd_H)$ into an $H_\gamma$-bicovariant differential calculus $(\Omega^1(H_\gamma), \dd_{H_\gamma})$ and similarly, a right $H$-covariant differential calculus $(\Omega^1(A), \dd)$ gets deformed to a right $H_\gamma$-covariant differential calculus $(\Omega^1(A_\gamma), \dd_\gamma).$   

Let $A$ be a right $H$-comodule algebra and let $B$ denote the algebra of coinvariants of $A.$ The authors of \cite{TwistPAschieriMain} showed that if $(A,B,H)$ is a quantum principal bundle for the universal calculus (see part b., Remark \ref{3rddecsayan3} for the definition), then the choice of a $2$-cocycle $\gamma$ on $H$ produces a new quantum principal bundle $(A_\gamma, B, H_\gamma)$ for the universal calculus. Furthermore, if $A$ is equipped with a left $K$-comodule algebra coaction of a Hopf-algebra $K$ such that the coactions of $H$ and $K$ on $A$ commute, then a $2$-cocycle $\sigma$ on $K$ yields a  quantum principal bundle $(\sA, \sB, H)$ for the universal calculus which deforms $(A, B, H)$. 
 
The goal of this article is to prove these results of \cite{TwistPAschieriMain} in the context of quantum principal bundles for general nonuniversal calculi. In order to explain our results, we need to introduce a few notations. For a right $H$-comodule algebra $A$ and the coinvariant subalgebra $B:= A^{{\rm co}(H)},$ a quantum principal bundle is given by a quintuple $(A, B, H, N_A, I_H),$ where $N_A$ is a certain right $H$-invariant sub-bimodule of the universal space of one-forms $\Omega^1_u(A)$ of $A$ and $I_H$ is a right ideal of ${\rm Ker}(\epsilon_H)$ invariant under the right adjoint action satisfying some compatibility conditions (see Definition \ref{def:qpb-non-uni}). This data in particular, corresponds to the choice of a right $H$-covariant differential calculus $(\Omega^1(A), \dd)$ and an $H$-bicovariant differential calculus $(\Omega^1(H), \dd_H).$ Our result Theorem \ref{16sep263} in Section \ref{sec:main} states that if $\gamma$ is a $2$-cocycle on $H,$ then we have a quantum principal bundle denoted by $(A_\gamma, B, H_\gamma, N_{A_\gamma}, I_{H_\gamma})$ whose underlying differential calculi on $A$ and $H$ are the $\gamma$-twisted differential calculi $(\Omega^1(A_\gamma), \dd_\gamma)$ and $(\Omega^1(H_\gamma), \dd_{H_\gamma})$ mentioned above.  

Section \ref{29thnov261} deals with a second formalism and follows the recipe of \cite[Subsection 3.2]{TwistPAschieriMain}. Here, the quantum principal bundle $(A, B, H, N_A, I_H)$ is equipped with an external symmetry (see Definition \ref{11thdec261}) given by a suitable left coaction of a Hopf-algebra $K$ on $A.$ In this framework, if $\sigma$ is a $2$-cocycle on $K,$ then we have a deformed quantum principal bundle $(\sA, \sB, H, N_{\sA}, I_H)$ with a deformed base algebra $\sB$ and an undeformed structure Hopf-algebra $H.$  This is the content of Theorem \ref{16sep262}.
The deformation of the Hopf-fibration $S^3 \rightarrow S^2$ studied in 
 \cite{gauntschenkel} can be viewed as  a particular case of our result.

As an application of our result, it follows that in both of the above formalisms, (strong) connections on the untwisted quantum principal bundle get deformed to (strong) connections on the twisted counterpart. Finally,  Section \ref{21stdec261} studies the effect of cocycles on  induced covariant derivatives on associated bundles.

  
\section{Preliminaries}
  \label{sec:prelim}

  Throughout this article, unless otherwise mentioned,  all vector spaces are defined over the field of complex numbers. Moreover, the tensor product taken over \(\C\)
   will be denoted simply by \(\ot\). Furthermore, for a unital algebra 
   \(B\), the balanced tensor product of two  \(B\)\nb-bimodules 
   will be denoted by \(\ot_{\scriptscriptstyle{B}}\).

  Let \(H\)~be a Hopf algebra with coproduct $\Delta,$ counit $\epsilon$ and antipode $S.$ Throughout this article, we will assume that the map $S$ is invertible and moreover, we will use the symbol $H^+$ to denote the subspace ${\rm Ker} (\epsilon)$ of $H.$ 
  
  A right \(H\)\nb-comodule is a pair $(V, \delta^V)$ where $V$ is a  vector space and
  \(\delta^{V} \colon V \to V\ot H\) is a right coaction, i.e,  $\delta^V$ is a $\mathbb{C}$-linear map satisfying the conditions: 
  \begin{equation}
     (\id \ot \Comult)\circ \delta^{V} = (\delta^{V}\ot \id)\circ \delta^{V},
     \quad \text{ and } \quad
     (\id \ot \epsilon)\circ \delta^{V} = \id.
  \end{equation}
  An element \(v\in V\) is said to be coinvariant if 
  \(\delta^{V}(v)= v\ot 1\). The subspace of all coinvariant elements of \(V\) will be denoted by
  \(V^{{\rm co}(H)}\defeq \{v\in V\mid \delta^{V}(v)= v\ot 1\}\).
  
  We shall employ the Sweedler notation for the coproduct, with the summation understood implicitly:
  \[
    \Comult(h)=\sw{h}, \qquad h\in H
  \]
  and moreover, we will write for $h \in H,$
  \[
    (\Comult \ot \id)\Comult(h)
    =(\id\ot\Comult)\Comult(h) 
    = \one{h}\ot\two{h}\ot\three{h}.
  \]
  Similarly, the right coaction of \(H\) on an element \(v\in V\) will be written in the Sweedler notation as 
  \[
    \delta^{V}(v) = \zero{v}\ot \one{v}, \qquad v\in V.
  \]
  
  We denote by \(\qMod{}{}{H}{}\) the monoidal category of right \(H\)\nb-comodules whose morphisms
are right  \(H\)\nb-covariant linear maps. 
  Given two objects \(V,W\) in \(\qMod{}{}{H}{}\), their tensor product
  \(V\ot W\) is again a right \(H\)\nb-comodule with the right \(H\)\nb-coaction
  \(\delta^{V\ot W}\colon V\ot W \to V\ot W\ot H\)
  defined by
  \[
    \delta^{V\ot W}(v\ot w)
    \defeq
    \zero{v}\ot \zero{w}\ot \one{v}\one{w},
    \qquad v\in V, w\in W.
  \]
  
  The monoidal category \(\qMod{H}{}{}{}\) of left $H$-comodules is defined similarly. If $(V, {}^V\!\delta)$ is an object of \(\qMod{H}{}{}{}\), then we will use the Sweedler notation
  $$ {}^V\!\delta (v) = \mone{v}\ot \zero{v}. $$

    In Section \ref{29thnov261},  we will be in  situations where a vector space is equipped with commuting left and right coactions of two Hopf-algebras. This brings us to the following definition.
\begin{definition} \label{1stsep264}
Suppose that $H$ and $K$ are two Hopf algebras. A vector space $V$ is said to be a $(K,H)$-bicomodule if $V$ is endowed with a left coaction $ {}^V\!\delta: V \rightarrow K \otimes V$ of $K$ and a right coaction $\delta^V: V \rightarrow V \otimes H$ of $H$ which commutes, i.e, 
\begin{equation*} \label{eq:bicomod-act-commut}
({}^V\!\delta\ot \id)\circ \delta^{V} = (\id \ot \delta^{V})\circ {}^V\!\delta.
\end{equation*} 
\end{definition}
The category of $(K,H)$- bicomodules with morphisms as left $K$-covariant and right $H$-covariant maps becomes a monoidal category as described in~\cite[Subection 2.2.4]{TwistPAschieriMain}. We will use the symbol $\qMod{K}{}{H}{}$ to denote this category.

  \begin{definition}
A unital algebra $A$ equipped with a right comodule-coaction $\delta^A$ of a Hopf-algebra $H$ is called a  right \(H\)\nb-comodule algebra if 
  \(\delta^{A}\) is a unital algebra homomorphism.  

     The notion of  left \(H\)\nb-comodule algebras is defined analogously.
  \end{definition}

Let us introduce  a few categories that will be used throughout the article.

For a Hopf algebra $H$ and a right $H$-comodule algebra $A,$ the symbol $ \qMod{}{A}{H}{} $ will denote the category whose objects are right $H$-comodules $(V, \delta^V)$, where $V$ is a left $A$-module satisfying the compatibility condition
$$ \delta^V (av) = a_{(0)} v_{(0)} \otimes a_{(1)} v_{(1)} $$
for all $a \in A, v \in V.$ The morphisms in  $ \qMod{}{A}{H}{} $ are left $A$-linear and right $H$-covariant maps.

Similarly,  the monoidal category $ \qMod{}{A}{H}{A} $ has objects as right $H$-comodules  $(V, \delta^V)$ such that $V$ is an $A$-bimodule satisfying the condition
$$ \delta^V (avc) =   a_{(0)} v_{(0)} c_{(0)} \otimes a_{(1)} v_{(1)} c_{(1)}   $$
for all $a,c \in A, v \in V..$   
A morphism between two objects in  $ \qMod{}{A}{H}{A} $ is an $A$-bilinear  map which is also right $H$-covariant. 

Finally, an object in the monoidal category $\qMod{H}{H}{H}{H}$ is an object 
$(V, {}^V\!\delta, \delta^V)$ in $ \qMod{H}{}{H}{} $ (see Definition \ref{1stsep264}) such that $V$ is also an $H$-bimodule satisfying the conditions
$$  {}^V\!\delta (hvk) = h_{(1)} v_{(-1)} k_{(1)} \otimes  h_{(2)} v_{(0)} k_{(2)}, ~ \delta^V (h v k) =   h_{(1)} v_{(0)} k_{(1)} \otimes  h_{(2)} v_{(1)} k_{(2)}   $$
for all $h, k \in H, v \in V. $

  \subsection{Differential calculi} \label{6thnov264}
 We recall the the notion of a differential calculus.

  \begin{definition}
    \label{15thoct263}
     Let \(A\) be a right $H$-comodule algebra. A first\nb-order right $H$-covariant differential calculus
      over \(A\) is a pair \((\Omega^1(A),\dd)\) such that
      \begin{enumerate}
        \item \(\Omega^1(A)\) is an object of \(\qMod{}{A}{H}{A}\);
        \item \(\dd\colon A\to \Omega^1(A)\) is a \(\C\)\nb-linear right $H$-covariant map such that
          \[
            \dd(ab)=(\dd a)b+a\dd b \qquad \text { for all } a,b\in A;
          \]
        \item \(\Omega^1(A)=\textup{span}\{a\dd b \mid a,b\in A\}.\)
      \end{enumerate}
  \end{definition}
  
  \begin{example}
    \label{prop:uni-fodc}
       \text{\ }
       Suppose that $A$ is a right $H$-comodule algebra. 
     \begin{enumerate}
      \item There exists a  canonical first order right $H$-covariant differential calculus 
       \((\Omega^1_u(A),\dd_u)\) called the universal first order differential calculus defined as 
         \[
            \Omega^1_u(A) = {\rm Ker} (m_A)\subseteq A\ot A,
            \quad
            \dd_u a= 1\ot a - a\ot 1
            \quad \text{ for all } a\in A,\] 
         where \(m_A\colon A\ot A\to A\) is the multiplication map. The right $H$-comodule structure $\delta^{\Omega^1_u(A)}: \Omega^1_u(A) \rightarrow \Omega^1_u(A) \otimes H $ is simply the restriction of the right $H$-coaction $\delta^{A \otimes A}: A \otimes A \rightarrow A \otimes A \otimes H. $

       \item Suppose that $N_A$ is a sub-bimodule of $\Omega^1_u(A)$ which is $H$-invariant, i.e, 
       $\delta^{\Omega^1_u(A)} (N_A) \subseteq N_A \otimes H. $ If 
       $$ \pi: \Omega^1_u(A) \rightarrow \Omega^1(A):= \frac{\Omega^1_u(A)}{N_A} $$
       denotes the canonical quotient map and $d: A \rightarrow \Omega^1(A)$ is defined as $d = \pi \circ d_u,$ then $(\Omega^1(A), d)$ is a first order right $H$-covariant differential calculus over $A.$

       Conversely,  any first order right $H$-covariant differential calculus $(\Omega^1(A), d)$ over $A$ is of this form. More concretely, 
       \begin{equation}
     \label{eq:NA-def}
           N_A 
           = 
           \left\{ 
             \sum_i a^i \ot b^i \in \Omega^1_u(A) 
             \mid 
             \sum_i a^i \dd(b^i) =0 
          \right\}
   \end{equation}
is an $H$-invariant sub-bimodule of $\Omega^1_u(A)$ and $\Omega^1(A) \cong \frac{\Omega^1_u(A)}{N_A} $ as objects in $\qMod{}{A}{H}{A}$ with $d = \pi \circ d_u$ under this identification.
    \end{enumerate}
  \end{example}

Now we  recall the definition  of bicovariant differential calculi 
over a Hopf algebra \(H\) and their classification, following the work of  Woronowicz (\cite{woronowicz1989differential}).

\begin{definition} \label{15thoct265}
 Let $(H, \Delta)$ be a Hopf-algebra. A first order bicovariant differential calculus over $H$ is a pair $(\Omega^1(H),d),$ where $\Omega^1(H)$ is an object of $\qMod{H}{H}{H}{H}$  and $d: H \rightarrow \Omega^1(H)$ is a derivation which is both left and right $H$-covariant.   
\end{definition}

Let us recall that if $H$ is a Hopf-algebra, then one has the canonical bijection
\begin{equation}
    {\rm ver}_H \colon H \ot H \to H \ot H, 
    \quad 
    h \ot k \mapsto h\one{k} \ot \two{k},
\end{equation} 
whose inverse  is given by 
  $${\rm ver}^{-1}_H(h \ot k) 
  = 
  h S(\one{k} ) \ot \two{k}.$$

  Moreover, we will also need  the right adjoint coaction $\Ad_{R,H}$ on a Hopf-algebra $H$ which is defined as:
  \begin{equation}
  \label{eq:adj-action}
    \Ad_{R,H} \colon H \to H \ot H, 
    \quad h \to \two{h}\ot S( \one{h}) \three{h},
\end{equation} 
where \(S\) is the antipode of \(H\).

  \begin{theorem} (\cite[Theorem 1.8]{woronowicz1989differential})
  \label{wor2}
    Let \(H\) be a Hopf algebra and \(I_H\) be a right  ideal of \(H^{+}\defeq {\rm Ker}(\epsilon)\) 
    such that
    \begin{equation*}
        \Ad_{R,H}(I_H) \subseteq I_H \ot H.
    \end{equation*}
    If \(N_H = {\rm ver}^{-1}_H( H \ot I_H)\), then 
    \(\Omega^1(H) = \Omega_u^1(H)/N_H\)
    is a bicovariant first order differential calculus on \(H\). 
    
    Conversely, any first order bicovariant  differential calculus over \(H\) 
    can be obtained in this way.
\end{theorem}

We will need a little more information about $I_H.$ For a first order bicovariant differential calculus $(\Omega^1(H), d),$ define the quantum Maurer-Cartan form (see \cite[equation (2.6), page 104]{BeggsMajid:Leabh}) as
        \begin{equation} \label{15thoct262}
            \omega_H \colon H^{+} \to {}^{\mathrm{co}(H)}\Omega^1(H), 
            \quad 
            h \mapsto S(\one{h}) \cdot \dd(\two{h}).
         \end{equation}
 Then $\omega_H$ is a morphism in $\qMod{}{}{H}{}$  between the objects $(H^+, {\rm Ad}_{R, H})$ and $({}^{\mathrm{co}(H)}\Omega^1(H), \delta^{\Omega^1(H)})$ and by the proof of \cite[Theorem 2.2.6]{BeggsMajid:Leabh}, we know that 
 \begin{equation} \label{15thoct261}
  I_H = {\rm Ker} (\omega_H).   
 \end{equation}

    \section{Cocycle deformation} 
In this section, we recall the results relating to cocycle deformations of Hopf algebras, comodule algebras and relative Hopf-modules that will be needed in this article.
    
   Let $(H, \Delta, S, \epsilon)$ be a Hopf algebra. We recall that $H\ot H$ is canonically
a coalgebra with coproduct $\Delta_{H\ot H}(h\ot k)=\one{h}\ot
\one{k}\ot \two{h}\ot \two {k}$ and counit $\epsilon_{H\otimes
H}(h\otimes k)=\epsilon(h)\epsilon(k)$ for all $ h,k\in H$. If $\phi, \psi$ are linear maps from $H\ot H$ to $\bbC$, the convolution $\phi * \psi$ is defined as
$$(\phi * \psi) (h\ot k )= \phi(\one{h}\ot \one{k}) \psi(\two{h}\ot \two{k}). $$
A linear functional $\phi$ on $H\ot H$ is said to be convolution invertible if there exists a linear functional $\psi$ on $H\ot H$ such that $\phi * \psi = \epsilon_{H\ot H}= \psi * \phi.$
  
   \begin{definition}
     Let~\(H\) be a Hopf algebra. A \(\C\)\nb-linear map 
     \(\g\colon H\ot H\longrightarrow \C\) is called a \(2\)\nb-cocycle on \(H\) 
     if 
     \begin{enumerate}[(i)]
       \item \(\g\) is convolution invertible;

       \item \(\g\) satisfies the \(2\)\nb-cocycle condition
       		\begin{equation}
		   \g(\one{g}\ot \one{h})\g(\two{g}\two{h}\ot k)
		   =
		   \g(\one{h}\ot \one{k})\g(g\ot \two{h}\two{k}) 
		\end{equation} for all \(g,h,k\in H\).
     \end{enumerate}
     The cocycle \(\g\) is called unital, if \(\g(h\ot 1)=\epsilon(h)=\g(1\ot h)\) for all \(h\in H\).
   \end{definition}

\begin{remark}
	All cocycles in this article will be assumed to be unital unless otherwise mentioned.
\end{remark}

   We shall denote the convolution inverse of \(\g\) by \(\gbar\). Let us note the following result.
   
   \begin{lemma}[{\cite[Lemma 2.16]{TwistPAschieriMain}}]
     \label{lm}
       Let~\(H\) be a Hopf algebra and $\g$ be a \(2\)\nb-cocycle on 
       \(H\) with it's convolution inverse $\gbar$. 
       Then the following are equivalent:
       \begin{enumerate}
          \item $\gbar$ is a \(2\)\nb-cocycle,
          \item $\gbar\left(\one{g}\one{h}\ot k\right) 
        		   \gbar\left(\two{g}\ot \two{h}\right)
		   =\gbar\left(g \ot \one{h}\one{k}\right)
		      \gbar\left( \two{h}\ot \two{k}\right), 
		      \quad g,h,k \in H.$
      \end{enumerate}
   \end{lemma}
   
   Moreover, from {\cite[eq (2.22)]{TwistPAschieriMain}}, we have the following result.
   
   \begin{lemma} \label{28thaug261}
   	Let \(H\) be a Hopf algebra and~\(\g\) be a  \(2\)\nb-cocycle on \(H\) 
	with  convolution inverse \(\gbar\). 
	Then the following maps  
	\begin{equation} \label{7thsep262}
    u_{\g} \colon H \to \C, 
		\quad h \mapsto \g\left( \one{h}\ot S(\two{h}) \right), ~ 
    		\bar{u}_{\g}\colon H \to \C, 
		\quad h\mapsto \gbar\left( S(\one{h})\ot \two{h}\right),
	\end{equation}
	are convolution inverse of each other.
    \end{lemma}

    In this notation, the following equation holds, which was proved in  \cite[Lemma 3.2]{TwistPAschieriMain}. 
    \begin{equation} \label{7thsep261}
         u_\g( \one{h}) \gbar( S(\two{h}) \ot k) 
        		=\g( \one{h} \ot S(\two{h})k), \quad h,k \in H.
\end{equation}

    Given a Hopf algebra \((H, \Comult, S, \epsilon)\) and a convolution invertible
    \(2\)\nb-cocycle \(\g\) on \(H\), one can deform (\cite{doicocycle}) the algebra structure of \(H\)
    while leaving the underlying coalgebra structure unchanged. 
    The cocycle \(\g\) induces a new multiplication $\cdot_\gamma$ defined by 
    \begin{equation} \label{1stsep268}
        h\mtg k 
            \defeq \g \left(\one{h}\ot \one{k}\right) \two{h}\two{k}
              \gbar\left(\three{h}\ot  \three{k}\right) 
    \end{equation}
    for all \(h,k\in H\).
    We denote this algebra by the symbol $\Hg.$ 
    Equipped with the unchanged coproduct 
    \(\Comult[\g]= \Comult\),  counit 
    \(\epsilon[\g]= \epsilon\)  and deformed antipode
    given by 
    \begin{equation} \label{7thsep263}
        S_{\g}(h)=u_\g\left(\one{h}\right) S\left(\two{h}\right)\bar{u}_{\g}\left(\three{h}\right), 
        \quad h\in H,
    \end{equation}
    \(\Hg\) acquires the structure of a Hopf algebra and we call $H_\gamma$ the
    cocycle deformation of \(H\) by \(\g\).

    If \((A, \delta^A)\) is a right \(H\)-comodule algebra, then the vector space $A$ can be equipped with a deformed product (to be denoted by $\cdot_\gamma$ by an abuse of notation) defined as:
  \begin{equation} \label{1stsep266}
     a\mtg b=\zero{a}\zero{b}\gbar(\one{a}\ot \one{b}), \quad a,b\in A.
  \end{equation}
We will use the notation $A_\gamma$ to denote the algebra $(A, \cdot_\gamma).$ The algebra $A_\gamma$ is equipped with the coaction $\delta^{A_\gamma}:= \delta^A$  making it into a right \(\Hg\)-comodule algebra. We refer to \cite[Subsection 2.3]{SMFounds} for the details.

\medskip 

\subsection{Twisting of relative Hopf modules} \label{13thoct261}

Throughout this section, $A$ will stand for a right $H$-comodule algebra. We will use the notations 
$\qMod{}{}{H}{},$ $\qMod{}{A}{H}{A}$ and $\qMod{}{A}{H}{}$ introduced in Section \ref{sec:prelim}. If $\gamma$ is a $2$-cocycle on $H,$ then we have a Hopf-algebra $H_\gamma$ and a right $H_\gamma$-comodule algebra $A_\gamma.$

For an object \((V, \delta^V)\) in \(\qMod{}{A}{H}{A},\) we define \(V_\g \defeq V\) as vector space
and equip it with the  right \(H\)\nb-coaction \(\delta^{V_{\g}}:= \delta^{V}\). 
Then \(V_\g\) becomes an object in the category \(\qMod{}{\Ag}{\Hg}{\Ag}\), 
where the left and right \(\Ag\)\nb-module structures are are given by
\begin{equation} \label{7thsep265}
    a \cdot _\g v = \zero{a} \cdot  v_{(0)} \gbar(\one{a}\otimes v_{(1)}), ~  v\cdot _\g a = v_{(0)} \cdot  \zero{a} \gbar(v_{(1)}\otimes \one{a}),
    \quad a\in \Ag, v \in V_{\g}.
\end{equation}

It is easy to see that we have  a functor
$$ \Gamma \colon \qMod{}{A}{H}{A} \to \qMod{}{\Ag}{\Hg}{\Ag},$$ 
  defined by
 \begin{equation*}
   \Gamma(V)\defeq V_\g, \quad \Gamma(f)= f,
 \end{equation*}
 for every object \(V \in \qMod{}{A}{H}{A}\) and morphism  $f$ in
 \( \qMod{}{A}{H}{A}.\)

Similarly, we also have functors $ \qMod{}{}{H}{}\ \rightarrow  \qMod{}{}{H_\gamma}{}   $ 
and $ \qMod{}{A}{H}{} \rightarrow  \qMod{}{A_\gamma}{H_\gamma}{},  $
to be denoted by the same symbol $\Gamma,$ by an abuse of notation.

The following result is well-known.

\begin{theorem}[{\cite[Proposition 2.21]{TwistPAschieriMain}}]
  \label{21stoct262}
  Let \(H\) be a Hopf algebra, $A$ be a right $H$-comodule algebra  and \(\g\colon H\ot H\to \C\) be a \(2\)\nb-cocycle on $H.$ 
  Then the following statements hold:
\begin{enumerate}
\item The functor
\begin{equation}
   \label{1stsep262}
    \Gamma \colon \qMod{}{}{H}{} \longrightarrow \qMod{}{}{\Hg}{}
  \end{equation}
  is a monoidal equivalence of categories.

\item The functor
    \begin{equation}\label{14thnov261}
      \Gamma : \qMod{}{A}H{}{} \to \qMod{}{A_\gamma}{H_\gamma}{}
     \end{equation}
    is an equivalence of categories.
    
     \item The functor
 \begin{equation}
   \label{1stSep261}
   \Gamma \colon \qMod{}{A}{H}{A}\to \qMod{}{\Ag}{\Hg}{\Ag}
 \end{equation} 
 is a monoidal equivalence of categories.
 \end{enumerate}
 The natural isomorphism $\varphi $ between the functors $ \ot_{\Ag} \circ ( \Gamma \times \Gamma) $ and $ \Gamma \circ \otimes_A $ for the monoidal equivalence in \eqref{1stSep261}
   is given by 
 \begin{equation*}
     \natiso{V}{W}\colon V_\g \ot_{\Ag} W_\g \to \Gamma(V\otimes W), 
     \quad v\ot_{\Ag} w \mapsto \zero{v}\ot_A \zero{w}\gbar\left(\one{v}\ot \one{w}\right).
 \end{equation*}
 The inverse $\varphi^{-1}_{V,W}$ is given by:
 \begin{equation} \label{7thsep266}
 \varphi^{-1}_{V,W} (v \otimes_A w) = v_{(0)} \otimes w_{(0)} \gamma (v_{(1)} \otimes w_{(1)}).
 \end{equation}
\end{theorem}

  In particular, if $A$ is a right $H$-comodule algebra, then
  $ \varphi^{-1}_{A, A}: \Gamma(A \otimes A) \rightarrow A_\gamma \otimes A_\gamma$ 
  will denote the isomorphism
  \begin{equation} \label{16thoct261}
   \varphi^{-1}_{A,A} (a \otimes b) = a_{(0)} \otimes b_{(0)} \gamma (a_{(1)} \otimes b_{(1)}).    
  \end{equation}

  As an application of Theorem \ref{21stoct262}, one can derive the following well-known result: 

\begin{theorem} (\cite[Section 5]{beggsmajidtwisting})
 \label{cd1}
    Suppose $(\Omega^1(A),\dd) $ be a right $H$\nb-covariant first order differential calculus (Definition \ref{15thoct263}) on \(A\). 
    For a \(2\)\nb-cocycle $\g$ on \(H\) let 
    $\Omega^1(\Ag)\defeq \Gamma(\Omega^1(A))$
    and 
    $\dd^\g \defeq \dd \colon \Ag \to \Omega^1(\Ag).$
     Then 
     $(\Omega^1(\Ag), \dd^\g)$ 
     is a right $\Hg$-covariant first order differential calculus on $\Ag$.
\end{theorem}

  \begin{remark}
  Let us note that if we take \(A=\mathbb{C}\) in \eqref{1stSep261}, we obtain the monoidal equivalence in \eqref{1stsep262}.
   By an abuse of notation, we will denote the natural isomorphism between the functors $\otimes \circ (\Gamma \times \Gamma)$ and $\Gamma \circ \otimes$ by the symbol $\varphi$ again. 
\end{remark}

 \subsection{Twisting of comodule coalgebras} \label{6thnov261}

 Let us recall the notion of comodule coalgebras at this point. 
\begin{definition}
    \label{1stSep263}
    Let~\(H\) be a Hopf-algebra. An object \((C,\delta^C)\) in \(\qMod{}{}{H}{}\) is called  an \(H\)-comodule coalgebra if there exists morphisms 
    \(\Delta_C\colon C\to C\ot C\) and \(\epsilon_C \colon C\to \mathbb{C}\) in \(\qMod{}{}{H}{}\) such that \((C,\Delta_C, \epsilon_C)\) is a coalgebra.
\end{definition}

The category of all $H$-comodule coalgebras is denoted by the symbol $\mathcal{C}^H.$

If $H$ is a Hopf-algebra, then it is obviously an $H$-comodule coalgebra via its coproduct. However, the most relevant example of a comodule coalgebra in this article will be given by the right adjoint coaction.

\begin{example} \label{15thsep261}
Let $H$ be a Hopf-algebra. Consider the right adjoint coaction $\Ad_{R,H}$ defined in \eqref{eq:adj-action}.
 Then $(H, \Ad_{R,H})$ is an $H$-comodule coalgebra with the same counit as that of $H.$
\end{example}

Since a Hopf algebra $(H, \Delta)$ is equipped with the coactions $\Delta$ and $\Ad_{R,H},$ we follow the convention of \cite{TwistPAschieriMain} to introduce the following notation:

\begin{remark} \label{15thsep262}
Whenever a Hopf algebra $K$ is viewed as a right $K$-comodule  via the right adjoint coaction $\Ad_{R,K},$ we use the symbol $\ul{K}$ to denote the pair $(K, \Ad_{R,K}).$  
\end{remark}

 We now discuss cocycle deformation of right \(H\)-comodule coalgebras. So let \(H\) be a Hopf-algebra, 
   \(\g\) be a \(2\)\nb-cocycle on $H$ and let $C$ be a   right \(H\)-comodule coalgebra.
  In order to construct a right $H_\gamma$-comodule coalgebra from this data, 
  we make use of the categorical equivalence 
  \(\Gamma\colon \qMod{}{}{H}{}\to \qMod{}{}{\Hg}{}\).
   As in the preceding construction, we set $C_\g \defeq C$ as vector space 
   and retain the same right \(H\)-coaction $\delta^{C_\g}\defeq \delta^C$ 
   so that $C_\g$ becomes a right $H_\gamma$-comodule.  However, the 
   coalgebra structure is deformed as:
  \begin{equation*}
    \Delta_{C_\g}\colon C_\g \to C_\g \ot C_\g, 
    \quad 
    c \mapsto \one{c} \otimes \three{c} \gamma (\two{c} \otimes \four{c})
    \zero{(\one{c})} \ot \zero{(\two{c})}  
        \g \left(\one{(\one{c})} \ot \one{(\two{c})} \right)
  \end{equation*}
  while the counit remains unchanged, i.e, $\epsilon_{C_\g}= \epsilon_C.$ 
   Thus \(\Gamma\) induces a categorical equivalence (see~\cite[Proposition 2.22]{TwistPAschieriMain}).
  
\begin{theorem}[{\cite[Proposition 2.22]{TwistPAschieriMain}}] \label{15thsep263}
    Let \(H\) be a Hopf-algebra and $\g$ be a \(2\)\nb-cocycle  on $H$.
    The functor 
    $\Gamma \colon \mathcal{C}^H \to \mathcal{C}^{\Hg}$ given by
    \begin{equation*}
        \Gamma (C)= C_\g, \quad \Gamma (f) = f, 
         \quad 
         \text{ for } C \in  \mathcal{C}^H, 
         \text{ and } f \in \textup{Mor}( \mathcal{C}^H)
        \end{equation*}
        is a categorical equivalence.
\end{theorem}

Let us note that the right adjoint action yields two canonical examples of $H_\gamma$-comodule coalgebra structures on $H_\gamma.$   

\begin{remark} 
Let $\gamma$ be a $2$-cocycle on a Hopf-algebra $H.$ 
\begin{enumerate}
\item Since $H_\gamma$ is a Hopf-algebra, it is equipped with the adjoint coaction
\[
   \Ad_{R,H_{\gamma}}
   \colon 
   \Hg \to \Hg \ot \Hg,
   \qquad
   h \mapsto \two{h} \ot S_\g(\one{h})\mtg \three{h}.
 \]
 Following the notation introduced in Remark \ref{15thsep262}, we will denote this $H_\gamma$-comodule  by the symbol $\underline{H_\gamma}.$

\item On the other hand, since $(\underline{H}, \Ad_{R,H})$ is an $H$-comodule coalgebra, Theorem \ref{15thsep263} yields the $H_\gamma$-comodule coalgebra   $\underline{H}_\gamma.$ 
 \end{enumerate}   
 \end{remark}

 However, these two $H_\gamma$-comodule coalgebras  are isomorphic. 

\begin{theorem} [{\cite[Theorem 3.4]{TwistPAschieriMain}}]
 \label{beta}
Let $u_{\g}, \bar{u}_{\g}: H \rightarrow \mathbb{C}$ be the maps defined in Lemma \ref{28thaug261}. Then    the $\C$-linear map 
     \[
        \beta \colon \ul{\Hg} \to \ul{H}_\g , 
         \quad h \mapsto \three{h} u_{\g} (\one{h})
          \gbar\left(S(\two{h})\ot \four{h}\right)
    \]
    is an isomorphism of right $\Hg$\nb-comodule coalgebras, with inverse
    \[
        \beta^{-1}\colon \ul{H}_\g \to \ul{\Hg}, 
        \quad h \mapsto \three{h} \bar{u}_\g (\two{h}) 
          \g \left(S(\one{h} )\otimes \four{h}\right).
    \]
\end{theorem}

\subsection{Hopf--Galois extensions and their deformations} \label{3rddec262}

\begin{definition} \label{15thsep264}
   Let~\(H\) be a Hopf\nb-algebra, 
     \(A\) be  a right \(H\)\nb-comodule algebra and
     $$ B=A^{{\rm co} (H)} := \{ b \in A: ({\rm id} \otimes  \pi) \Delta (b) = b \otimes 1   \}$$
     be the algebra of coinvariant elements in $A.$
    Then the triplet  $(A, B, H)$ is called  a Hopf-Galois extension if   the map 
    \begin{equation} \label{3rdsep263}
        \underline{{\rm ver}}_A : A \ot_B A \to A\ot H,
        \quad a\ot_B b \to a\zero{b} \ot \one{b}
    \end{equation}
    is bijective. 
\end{definition}

If $(A, \delta^A)$ is a right $H$-comodule algebra, then \(A\ot \ul{H}\) is an object of the category \(\qMod{}{A}{H}{A}\).
 Explicitly, the right \(H\)\nb-coaction 
 \(\delta^{A\ot \ul H} \colon A\ot \ul{H}\to A\ot \ul{H}\ot H\) is given by
 \[
   \delta^{A\ot \ul H}(a\ot h)
   = \zero{a}\ot \two{h}\ot \one{a}S(\one{h})\three{h}.
 \]
 This is simply the tensor product coaction of $\delta^A$ and $\Ad_{R, H}.$ On the other hand, 
  the $A$\nb-bimodule structures on $ A \ot \ul H$ are given by:
 \begin{align*}
     a \cdot ( b \otimes h) = ( ab) \otimes h, ~ (b \ot h) \cdot a = b \zero{a} \ot h \one{a}
     \quad a,b \in A, \text{ and } h \in H.
 \end{align*}

 \begin{remark} \label{13thoct262}
 It is well-known (see \cite[Proposition 2.10]{TwistPAschieriMain} for example) that  the  map 
   \(\underline{{\rm ver}}_A \colon A \ot_B A \to A \ot \ul{H}\), defined in \eqref{3rdsep263} 
   is a morphism in \(\qMod{}{A}{H}{A}\) with respect to the  
   \(\qMod{}{A}{H}{A}\) structure on \(A \ot \ul{H}\) described above.
 \end{remark}

Now, let $(A, B, H)$ be a Hopf-Galois extension as above and $\gamma$ be a $2$-cocycle on $H.$ Then by the prescription of Subsection \ref{13thoct261}, we have a right $H_\gamma$-comodule algebra $A_\gamma.$ Interestingly, the base algebra $B$ is undeformed in this case.

\begin{remark}
Since $B = A^{{\rm co} (H)},$ it follows from \eqref{1stsep266} that $B_\gamma = B$ as algebras and $B = (A_\gamma)^{{\rm co} (H_\gamma)}.$ 
\end{remark}

In fact, the following result holds:

\begin{theorem} (\cite[Corollary 3.7]{TwistPAschieriMain}, \cite[Theorem 5.3]{montgomeryschneider})
  \label{corr:deform-HGE}
    Let $(A,B,H)$ be a Hopf-Galois extension and $\g$ be a
    \(2\)\nb-cocycle on $H.$ Then the map
    \begin{equation*}
    \underline{\ver}_{A_\gamma} \colon
\Ag \ot_B \Ag \to \Ag \ot \ul{\Hg},
 \quad
 a\ot_B c
 \mapsto a \cdot_\gamma c_{(0)} \otimes c_{(1)} =
 \zero{a}\zero{c}\ot c_{(2)}\gbar(\one{a}\ot \one{c})
\end{equation*}
   is surjective.
   
    In other words, $(\Ag, B, \Hg)$ is also a Hopf\nb--Galois extension.  
\end{theorem}

\subsection{Deformation in the presence of external symmetries} \label{18thnov261}
In this subsection, we discuss the cocycle deformation procedure under the external symmetry of a Hopf-algebra as developed in  \cite[Subsection 2.2.4]{TwistPAschieriMain}. We will need the notion of a $(K, H)$-bicomodule and the notation $\qMod{K}{}{H}{}$ introduced in Definition \ref{1stsep264}.

\begin{definition} \label{1stsep265}
   Let \(K\) and \(H\) be Hopf algebras. A $(K,H)$-bicomodule algebra is a triplet $(A, {}^A\!\delta, \delta^A),$ where  ${}^A\!\delta: A \rightarrow K \otimes A $ and $\delta^A: A \rightarrow A \otimes H$ are commuting comodule algebra coactions on the algebra $A.$ 
   \end{definition}
If $A$ is a $(K,H)$-bicomodule algebra, then the symbol 
\(\qMod{K}{A}{H}{A}\) will denote the monoidal category whose objects are   \(A\)\nb-bimodules equipped with a \((K,H)\)\nb-bicomodule structure such that the left and right
   \(A\)\nb-actions are morphisms in the category \(\qMod{K}{}{H}{}\).
  Morphisms in  \(\qMod{K}{A}{H}{A}\)
  are \(A\)\nb-bimodule maps that are simultaneously
  left \(K\)\nb-covariant and right \(H\)\nb-covariant.

Now let \(A\) be a $(K,H)$-bicomodule algebra and  \(\sigma\) be a \(2\)-cocycle on \(K\). Then we have the \(\sigma\)-twisted Hopf-algebra \(K_\sigma\)
and analogous to \eqref{1stsep266}, we have a left \(K_\sigma\)-comodule algebra denoted by \({}_\sigma A\) with multiplication defined as:
\begin{equation}
  \label{1stsep267}
    a\  {}_\sigma\!\cdot b=
    \sigma(\mone{a}\ot \mone{b})\zero{a}\zero{b}
    \quad \text{ for all }a,b\in {}_\sigma A.
\end{equation}
Note that \({}_\sigma A\) is still a right $H$-comodule algebra.  

In the above framework, if we assume that  \(V\) is an object of 
\(\qMod{K}{A}{H}{A}\), then \({}_\sigma V\) is an object of 
\(\qMod{K_\sigma}{\sA}{H}{\sA}\) via \({}_\sigma A\)-bimodule structure defined by
  \begin{equation} \label{12thdec262}
    a\  {}_\sigma \!\!\cdot v =
    \sigma(\mone{a} \ot \mone{v})\zero{a}\zero{v}, ~
    v\  {}_\sigma\!\! \cdot a =
    \sigma(\mone{v} \ot \mone{a})\zero{v}\zero{a}.
    \end{equation}

In fact, we have an equivalence of categories
\begin{equation} \label{3rddec261}
  \Sigma \vcentcolon \qMod{K}{A}{H}{} \longrightarrow \qMod{K_\sigma}{{}_\sigma A}{H}{}  
\end{equation}
as well as a monoidal equivalence:
\begin{equation}
  \label{3rdsep261}
    \Sigma \vcentcolon \left(\qMod{K}{A}{H}{A},\ot_{A}\right)
         \longrightarrow 
         \left(\qMod{K_\sigma}{{}_\sigma A}{H}{{}_\sigma A},\ot_{{}_\sigma A}\right)
\end{equation}
with associated natural isomorphisms
\begin{equation*} 
    \natiso{V}{W}^{l} \colon {}_{\s}V \ot_{\sA} {}_{\s}W \to \Sigma(V\ot_A W), ~  
    v \ot_{\sA} w\mapsto  \s(\mone{v}\ot \mone{w}) \zero{v}\ot_A \zero{w}.
\end{equation*}
At this stage, let us assume that \(\g\) is a \(2\)-cocycle on \(H\). Then we have a $(K_\sigma,H)$-bicomodule algebra \(({}_\sigma A)_\g\). Similarly, one can make sense of the algebra \({}_{\sigma}(\Ag)\) and as a consequence of~\cite[Proposition 2.26]{TwistPAschieriMain} it follows that 
$({}_{\sigma} A)_{\g}={}_{\sigma}(\Ag)$ and hence we will simply denote this algebra by \({}_\sigma {\Ag}\).

\begin{remark}
    If \(K=H=A\), then using the equation~\eqref{1stsep266}, \eqref{1stsep267} and \eqref{1stsep268}, it follows that \(_\g \Ag\) coincides with \(\Hg\) as algebras.
\end{remark}

Using this observation, along with the fourth assertion of~\cite[Proposition 2.27]{TwistPAschieriMain}, one recovers the following result proved in~\cite{majid-oeckl}.

\begin{proposition}[{\cite[Theorem 2.5 and Proposition 3.2]{majid-oeckl}}] \label{15thoct264}
    Let~\(\g\) be a \(2\)-cocycle on a Hopf-algebra  \(H\).Then we have a monoidal equivalence
    \begin{equation}
      \label{3rdsep262}
        \Gamma \vcentcolon 
        \qMod{H}{H}{H}{H} \longrightarrow \qMod{\Hg}{\Hg}{\Hg}{\Hg}.
        \end{equation}
        Here, the deformed bimodule structures are defined by
        \begin{equation} \label{7thsep264}
        a \cdot_\gamma v = \gamma (a_{(1)} \otimes v_{(-1)}) a_{(2)} v_{(0)} \overline{\gamma} (a_{(3)} \otimes v_{(1)}), ~ v \cdot_\gamma a = \gamma ( v_{(-1)} \otimes a_{(1)})  v_{(0)} a_{(2)} \overline{\gamma} ( v_{(1)} \otimes a_{(3)}).
        \end{equation}

 Moreover, if $(\Omega^1(H), \dd_H)$ is an $H$-bicovariant differential calculus over $H$ in the sense of Definition \ref{15thoct265}, and we define $\Omega^1(H_\gamma):= \Gamma(\Omega^1(H)),$ $\dd_{H_\gamma}:= \dd_H: H_\gamma \rightarrow \Omega^1(H_\gamma), $ then $(\Omega^1(H_\gamma), \dd_{H_\gamma})$ is an $H_\gamma$-bicovariant differential calculus over $H_\gamma.$          
\end{proposition}

\section{Cocycle deformation of  quantum principal bundles }
   \label{sec:main}

  In this section, we deform a quantum principal bundle by a $2$-cocycle on the structure Hopf algebra. We should mention that for quantum principal bundles for the universal calculus (see Remark \ref{3rddecsayan3}), this was already done by the authors of \cite{TwistPAschieriMain}. We refer to Remark \ref{15thdec261} for explanation. In Subsection \ref{15thdec262}, we show that principal connections also undergo deformations in this framework.
 
 Let us begin by introducing quantum principal bundles. 
 
 \begin{definition} (\cite[Definition 4.9]{qgpgauge})
  \label{def:qpb-non-uni} 
    Let \(H\) be a Hopf algebra and
    let \(A\) be  a right \(H\)\nb-comodule algebra with coinvariant subalgebra 
    \(B = A^{\mathrm{co}(H)}\). Suppose that \((\Omega^1(A), \mathrm{d})\) is a 
    right \(H\)\nb-covariant first order differential calculus on \(A\) determined by an 
    \(A\)\nb-subbimodule \(N_A\subseteq\Omega_u^1(A)\) 
    and \( (\Omega^1(H), \mathrm{d}_H ) \) is a bicovariant first order differential calculus on \(H\) 
    determined by \(\Ad_{R,H}\)\nb-invariant ideal \(I_H\) of \(H^{+}\). 
    Then the data \((A,B,H, N_A, I_H)\) is called a 
    \emph{quantum principal bundle} on \(B\) 
    (with respect to the differential calculi determined by \(N_A\) and \(I_H\)) 
    if the following conditions hold:
    \begin{enumerate}[(i)]
        \item the  map 
          \begin{equation} \label{19thnov262}
            \ver_A \colon A\ot A \to A \ot \ul H,
            \quad 
            a\ot b \mapsto a \zero{b} \ot \one{b}
        \end{equation}
        is surjective; 
        \item the following containment holds:
        \begin{equation} \label{6thsep261}
        \ver_A(N_A) \subseteq A \ot I_H;
        \end{equation}
        \item let   \(\pi_{I_H}: H^{+}\to H^{+}/I_H\) denote the usual quotient map and moreover, let 
  $\Omega^1(B)  \defeq {\rm Span} \{ b \mathrm{d}(c): b, c \in B \}.$    
  
       If we  define 
        		\(\chi_A : \Omega^1(A) \to A \ot (H^{+}/I_H)\) 
		by 
        		\begin{equation} \label{10thnov262}
            	  \chi_A ( [\eta])= (\id \ot \pi_{I_H}) \circ \ver_A(\eta), 
	  	   \quad \eta \in \Omega^1_u(A),
        		\end{equation}
        	where $[\eta]$ denotes the equivalence class of $\eta$ in $\Omega^1(A)=\Omega^1_u(A)/ N_A$, then $${\rm Ker} (\chi_A) = A \Omega^1(B)A. $$  
	  \end{enumerate}   
\end{definition}
Following the classical convention, we will say that a quantum principal bundle $(A, B, H, N_A, I_H)$ has base algebra $B$ and the structure Hopf-algebra $H.$
\begin{remark}\label{3rddecsayan3}
\begin{enumerate}
    \item[(a)]The third condition of Definition \ref{def:qpb-non-uni} tacitly uses the following well-known fact:

   if D is a right $H$-comodule algebra, then $\ver_D (\Omega^1_u(D)) \subseteq D \otimes H^+. $

    \item[(b)] For the particular choice $N_{A}= \{ 0\}$ and $I_H = \{ 0\}$ conditions $(i), (ii)$ and $(iii)$ in Definition \ref{def:qpb-non-uni} reduces:
    \begin{enumerate}
        \item [(i)] the map 
         $$ \ver_A : A \otimes A \to A \otimes \underline{H}, ~ a\otimes b \mapsto ab_{(0)}\otimes b_{(1)}$$
    is surjective; 
        \item[(ii)]  ${\rm Ker} ( \ver _A |_{\Omega^1_u(A)})= A \Omega^1_u(B)A.$ 
    \end{enumerate}
    In this case we refer to the triplet $(A, B, H)$ as a quantum principal bundle for the universal calculus.
 \end{enumerate}   
\end{remark}
  The notion of quantum principal bundle for the universal calculus agrees with the notion of Hopf-Galois extension by the following theorem. 

\begin{theorem} (\cite[Proposition 1.6]{hajacstrong})
    \label{fs}
    Let~\(H\) be a Hopf\nb-algebra and 
     \(A\) be a right \(H\)\nb-comodule algebra, \(B=A^{\mathrm{co}(H)}\). 
    Then \((A,B,H)\) is a quantum principal bundle for the universal calculus if and only if the triplet $(A, B, H)$ is a Hopf-Galois extension in the sense of Definition \ref{15thsep264}.
    \end{theorem}

For the rest of this section, $(A,B,H, N_A, I_H)$ will denote a quantum principal bundle as in Definition \ref{def:qpb-non-uni} and $\gamma$ will stand for a $2$-cocycle on $H.$ Our goal is to show that  $(A,B,H, N_A, I_H)$ deforms to a new quantum principal bundle in the presence of $\gamma.$

 The definition of a  quantum principal bundle $(A,B,H, N_A, I_H)$ requires the data of two differential calculi, namely, a right $H$-covariant differential calculus $(\Omega^1(A), \mathrm{d})$ on $A,$ and an $H$-bicovariant one $(\Omega^1(H), \dd_H)$ on $H.$ In the presence of a $2$-cocycle $\gamma$ on $H,$ $(\Omega^1(A), \mathrm{d})$ gets twisted to a right $H_\gamma$-covariant differential calculus $(\Omega^1(A_\gamma), \dd^\gamma)$ over $A_\gamma$ (see Theorem \ref{cd1}) while $(\Omega^1(H), \mathrm{d}_H)$ gets twisted (see Theorem \ref{15thoct264}) to an $H_\gamma$-bicovariant differential calculus $(\Omega^1(H_\gamma), \mathrm{d}_{H_\gamma})$ over $H_\gamma.$ 

However, by virtue of (2) of Example \ref{prop:uni-fodc} and Theorem \ref{cd1}, the right $H_\gamma$-covariant differential calculus $(\Omega^1(A_\gamma), \dd^\gamma)$ is determined by an $H_\gamma$-invariant sub-bimodule $N_{A_\gamma}$ of $\Omega^1_u(A_\gamma).$ On the other hand, a combination of  Theorem \ref{wor2} and  Proposition \ref{15thoct264} shows that the $H_\gamma$-bicovariant differential calculus   $(\Omega^1(H_\gamma), \dd_{H_\gamma})$ is determined by  an ${\rm Ad}_{R, H_\gamma}$-invariant right ideal $I_{H_\gamma}$ of  $(H_\gamma)^+.$  
 
  We will actually prove that $(A_\gamma, H_\gamma, B, N_{A_\gamma}, I_{H_\gamma})$ is another quantum principal bundle. 
In order to do this, we need to relate $N_{A_\gamma}$ and $I_{H_\gamma}$ with $N_A$ and $I_H$ respectively. This is what we will do in the next few results. 

We start by relating $N_A$ and $N_{A_\gamma}$ in the next lemma, where we use the map $\varphi^{-1}_{A,A}: \Gamma(A \otimes A) \rightarrow A_\gamma \otimes A_\gamma $ as in \eqref{16thoct261}.

\begin{lemma} 
  \label{na}
    Let $(\Omega^1(A),\dd)$ be a right $H$-covariant first order differential calculus on $A$ 
    and $\g$ be a \(2\)\nb-cocycle on $H$. 
    Let $(\Omega^1(\Ag), \dd^\g)$ be as in Theorem~\ref{cd1} 
    then $N_{\Ag} = \varphi^{-1}_{A,A}( \Gamma(N_A)).$
\end{lemma}

\begin{proof}
 By \eqref{eq:NA-def}, we have
  \begin{align*}
    N_{\Ag} 
    &= \left\{ 
    	\sum_i a^i \otimes b^i \in \Omega^1_u(\Ag)
	\mid 
	\sum_i a^i \cdot_\g \dd^\g(b^i) =0 
	\right\}\\
    &= \left\{ 
    	\sum_i a^i \otimes b^i \in \Omega^1_u(\Ag)
	\mid
	 \sum_i \zero{a^i} \dd(\zero{b^i}) \gbar(a^i_{(1)} \ot b^i_{(1)})
   	 =0 
	 \right\}.
  \end{align*}
  
  Now, for $\sum_i a^i \ot b^i \in \Gamma( N_A),$ we have 
  \[
   \varphi^{-1}_{A,A}\left( \sum_i a^i \ot  b^i\right)
    =\sum_i \zero{a^i} \otimes \zero{b^i} \g(a^i_{(1)} \ot b^i_{(1)})
   \] 
  and moreover by \eqref{7thsep266} 
    \begin{align*}
        \sum_i \zero{a^i} \cdot _\g \dd^\g( \zero{b^i}) \g( \one{a^i} \ot \one{b^i})
       &= \sum_i \zero{a^i} \cdot \dd( \zero{b^i}) 
       		\gbar( \one{a^i} \ot \one{b^i}) \g( \two{a^i} \ot \two{b^i})\\
       &=\sum_i a^i \cdot \dd(b^i)\\
      &=0.
    \end{align*}
   Therefore, \eqref{eq:NA-def} implies that $\varphi^{-1}_{A,A}(\Gamma(N_A)) \subseteq N_{\Ag}$.

  On the other hand, for 
  $\sum_i a^i \otimes_{A_\gamma} b^i \in N_{\Ag}$ 
  we have 
  \[
    \natiso{A}{A}\left( \sum_i a^i \otimes_{A_\gamma} b^i\right) 
     = \sum_i \zero{a^i} \ot \zero{b^i} \gbar( a^i_{(1)} \ot b^i_{(1)}).
   \] 
  Let us view $\sum_i \zero{a^i} \ot \zero{b^i} \gbar( a^i_{(1)} \ot b^i_{(1)})$ as an element of $A \otimes A.$ Then
  \begin{align*}
   & \cdot ({\rm id} \otimes \dd) (\sum_i \zero{a^i} \ot \zero{b^i} \gbar( a^i_{(1)} \ot b^i_{(1)}))\\ 
   &= \sum_i \zero{a^i}\cdot \dd(\zero{b^i}) \gbar(\one{a^i} \ot \one{b^i})\\
     &= \sum_i a^i \cdot_\g \dd^\g( b^i) ~ ({\rm by} ~ \eqref{7thsep265})\\
     &= 0
  \end{align*}
  since $\sum_i a^i \otimes_{A_\gamma} b^i \in N_{A_\gamma} $ and we have applied \eqref{eq:NA-def}.

  Therefore, $\natiso{A}{A}(N_{\Ag}) \subseteq \Gamma(N_A)$ 
  and this concludes the proof of the lemma.
\end{proof}

\begin{remark} \label{11thdec262}
    It is easy to see that the  morphism 
    $\varphi_{A,A} \colon A_\gamma \otimes A_\gamma \to (A \otimes A)_\gamma$
        restricts to a map
        $$ \varphi_{A,A}: \Omega^1_u(A_\gamma) = {\rm Ker} (m_{A_\gamma}) \rightarrow \Gamma(\Omega^1_u(A)) = \Gamma ({\rm Ker} (m_A) ). $$
    In fact, an application of the identities $\overline{\gamma} \ast \gamma = \epsilon \otimes \epsilon = \gamma \ast \overline{\gamma} $ shows that the map  defines an isomorphism in \(\qMod{}{\Ag}{\Hg}{}\)
    with inverse given by 
    \begin{equation*}
    \varphi_{A,A}^{-1}\colon \Gamma(\Omega^1_u(A)) \to \Omega_u^1(\Ag),
    \quad
    a\ot b \mapsto \zero{a}\ot b _{(0)} \g(\one{a}\ot \one{b}).
    \end{equation*}
\end{remark}

An immediate application of Lemma \ref{na} shows that the following definition makes sense.

\begin{definition}
    We define
    $$ {\overline{\varphi_{A,A}}}: \Omega^1(A_\gamma) \rightarrow \Omega^1(A_\gamma) ~ {\rm as} ~ {\overline{\varphi_{A,A}}} ([\eta]) = [\varphi_{A,A}(\eta)], $$
    where $[\eta]$ denotes the class of $\eta \in \Omega^1_u(A_\gamma) $ in $\Omega^1(A_\gamma) =  {\Omega^1_u(A_\gamma)}/{N_{A_\gamma}}, $ and we have identified ${\Gamma(\Omega^1_u(A))}/{\Gamma(N_A)}$ with $\Gamma((\Omega^1(A))) = \Omega^1(A_\gamma). $
\end{definition}

Then we have the following corollary.

\begin{corollary} \label{10thnov263}
The map ${\overline{\varphi_{A,A}}}: \Omega^1(A_\gamma) \rightarrow \Omega^1(A_\gamma)$ is an isomorphism in $\qMod{}{A_\gamma}{\Hg}{A_\gamma}$ and satisfies the following commutative diagram:
\begin{equation}\label{14thnov262}
\begin{tikzcd}
	{\Omega^1_u(A_\gamma)} & {\Gamma(\Omega^1_u(A))} \\
	{\Omega^1(A_\gamma)} & {\Gamma(\Omega^1_u(A))/\Gamma(N_A)}
	\arrow["{\varphi_{A,A}}", from=1-1, to=1-2]
	\arrow[from=1-1, to=2-1]
	\arrow[from=1-2, to=2-2]
	\arrow["{\overline{\varphi_{A,A}}}", from=2-1, to=2-2]
\end{tikzcd}
 \end{equation}
Here, the vertical maps are the canonical quotient maps.

  Moreover, 
 \begin{equation} \label{3rdnov262}
 \overline{\varphi_{A,A}}(A_\gamma \cdot_\gamma \Omega^1(B)\cdot_\gamma A_\gamma)= \Gamma( A \Omega^1(B)A).
 \end{equation}   
\end{corollary}
\begin{proof}
  The isomorphism of $\overline{\varphi_{A,A}}$ is straightforward to verify. For the second assertion, we note that 
  $$ \Omega^1(B) = {\rm Span} \{ b \dd (c): b,c \in B  \} = {\rm Span} \{  [b \dd_u(c)]: b,c \in B  \} $$
  and therefore, 
 $$ A_\gamma \cdot_\gamma \Omega^1(B) \cdot_\gamma A_\gamma = {\rm Span} \{ a \cdot_\gamma [\eta] \cdot_\gamma c: a,c \in A_\gamma, \eta \in \Omega^1_u(B)  \}. $$
 Moreover, since 
 $\varphi_{A,A}^{-1} (\eta) = \eta $ for all $\eta \in \Omega^1_u(B),$ it follows that for all $a,c \in A_\gamma$ and $\eta \in \Omega^1_u(B),$
 $$ (\overline{\varphi_{A,A}})^{-1}(a \cdot_\gamma [\eta] \cdot_\gamma c) = a \cdot_\gamma (\overline{\varphi_{A,A}})^{-1} ([\eta]) \cdot_\gamma c = a \cdot_\gamma [\eta] \cdot_\gamma c,  $$
 which completes the proof.
\end{proof}

In the following lemma, we will use the $H_\gamma$-comodule coalgebra isomorphism $\beta$ (see Theorem~\ref{beta}) from $\underline{H_\gamma}$ to $(\underline{H})_\gamma$. Moreover, let us denote
$$ (\underline{H_\gamma})^+ = \{ x \in \underline{H_\gamma}: \epsilon_{\underline{H_\gamma}} (x) = 0   \} \subseteq \underline{H_\gamma} ~ {\rm and} ~ (\underline{H})_\gamma ^+ = \{ x \in {\underline{H}}_\gamma: \epsilon_{\underline{H}_\gamma} (x) = 0   \} \subseteq (\underline{H})_\gamma, $$
where $\epsilon_{\underline{H_\gamma}}$ and $\epsilon_{{\underline{H}}_\gamma}$ are the counits on the comodule coalgebras $\underline{H_\gamma}$ and $(\underline{H})_\gamma$ respectively.

\begin{lemma} \label{6thnov265}
    We have
      $\beta ( (\underline{H_\gamma})^+ )=  (\underline{H})_\gamma ^+$.
 \end{lemma}
 \begin{proof}
From Subsection \ref{6thnov261}, we know that under the cocycle deformation of a comodule coalgebra, the counit remains unchanged. We will use this fact in the proof. 
For $h \in (\underline{H_\gamma})^+,  $ we have 
   \begin{align*}
      \epsilon_{\underline{H}_\gamma} (\beta(h)) &= \epsilon_{\underline{H}} (\beta(h)) = \epsilon (\beta(h))\\
     &= \epsilon (\three{h}) u_\g (\one{h}) 
     	\overline{\g} ( S(\two{h} )\ot \four{h})\\
     &= u_\g (\one{h}) 
     	\overline{\g} ( S(\two{h} )\ot \three{h})\\
     &= \g( \one{h} \ot S(\two{h})\three{h}) ~ {\rm (} {\rm by} ~ \eqref{7thsep261} {)}\\
     &= \g(h \ot 1) =\epsilon(h)=0,
 \end{align*}
 which proves that $\beta( ( \underline{H_\gamma})^+) \subseteq ( \underline{H} )^+_\gamma. $ 
 
 Similarly,  for $ h \in (\underline{H})_\gamma^+,$ we use the definition of $\overline{u}_\gamma$ (see \eqref{7thsep262}) and the identity $ \overline{\gamma} \ast \gamma = \epsilon \otimes \epsilon$ to compute 
 \begin{align*} 
\epsilon_{\underline{H_\gamma}} (\beta^{-1}(h))  &=\epsilon(\three{h}) \bar{u}_\g (\two{h}) 
  	\g ( S(\one{h} )\ot \four{h})\\
  &=\bar{u}_\g (\two{h}) 
  	\g ( S(\one{h} )\ot \three{h})\\
  &=\gbar( S(\two{h}) \ot \three{h}) 
  	\g(S(\one{h} ) \ot \four{h})\\
  &= \epsilon(S(\one{h}) \epsilon (\two{h})\\
  &= \epsilon(\one{h}) \epsilon(\two{h})\\
  &=\epsilon(h)=0.
 \end{align*}
 This completes the proof. 
\end{proof}

Now we prove the desired relation between $I_H$ and $I_{H_\gamma}.$ To that end, note that since $(I_H, {\rm Ad}_{R, H})$ is an object of $\qMod{}{}{H}{},$ the monoidal equivalence $ \Gamma \colon \qMod{}{}{H}{} \longrightarrow \qMod{}{}{\Hg}{}$ as in \eqref{1stsep262} yields a subobject $\Gamma(I_H)$ of $(\underline{H})_\gamma.$

 \begin{lemma}  \label{6thnov262}
 Let $\Gamma $ denote the monoidal equivalence between the categories $\qMod{}{}{H}{}$ and $\qMod{}{}{\Hg}{}.$ Then
 \begin{equation}\label{3rddecsayan1}
     \beta ( I_{H_\gamma})=\Gamma(I_H).
 \end{equation}
     Consequently $\beta $ induces an isomorphism 
$\overline{\beta}: {(\underline{H_\gamma})^+}/{I_{H_\gamma}} \rightarrow {(\underline{H})^+_\gamma}/{\Gamma(I_H)} $ 
such that the following diagram commutes
\begin{equation}\label{14thnov263}
 \begin{tikzcd}
	{(\underline{H_\gamma})^+} & {(\underline{H})_\gamma^+} \\
	{(\underline{H_\gamma})^+/I_{H_\gamma}} & {(\underline{H})_\gamma^+/\Gamma(I_H),}
	\arrow["\beta", from=1-1, to=1-2]
	\arrow["{\pi_{I_{H_\gamma}}}", from=1-1, to=2-1]
	\arrow["{\pi_{\Gamma(I_H)}}", from=1-2, to=2-2]
	\arrow["{\overline{\beta}}", from=2-1, to=2-2]
\end{tikzcd}
\end{equation}
where $\pi_{I_{H_\gamma}}: (\underline{H_\gamma})^+ \rightarrow (\underline{H_\gamma})^+/I_{H_\gamma} $ and $\pi_{\Gamma(I_H)}: (\underline{H})_\gamma^+ \rightarrow (\underline{H})_\gamma^+/\Gamma(I_H)$ are the canonical quotient maps.
\end{lemma}
 \begin{proof}
Since $\beta: \underline{H_\gamma} \rightarrow \underline{H}_\gamma$ is an isomorphism (see Theorem \ref{beta}), the isomorphism of $\overline{\beta}$ follows from Lemma \ref{6thnov265} and the equality $\beta( I_{H_\gamma})= \Gamma(I_H)$. 

For proving the equality $\beta(I_{H_\gamma})=\Gamma(I_H),$ we start by recalling that (see \eqref{15thoct261})  $I_H = {\rm Ker} (\omega_H) , $ where $ \omega_H \colon H^{+} \to {}^{\mathrm{co}(H)}\Omega^1(H) $ is a  
 morphism in $\qMod{}{}{H}{},$ where $H^+$ and $ {}^{\mathrm{co}(H)}\Omega^1(H) $ are equipped with the coactions  ${\rm Ad}_{R, H}$ and $\delta^{\Omega^1(H)}$ respectively. 

Therefore, we have a morphism
$$ \Gamma (\omega_H): (\underline{H^+})_\gamma \rightarrow  \Gamma ({}^{\mathrm{co}(H)}\Omega^1(H)) = {}^{\mathrm{co}(\Hg)}\Omega^1(\Hg), $$
since the right $H_\gamma$-coaction on ${}^{\mathrm{co}(\Hg)}\Omega^1(\Hg)$ coincides with the right $H$-coaction on ${}^{\mathrm{co}(H)}\Omega^1(H).$ 

Since the counit is undeformed under the cocycle deformation of comodule coalgebras (as well as Hopf-algebras), we have $ (\underline{H}_\gamma)^+ = (\underline{H^+})_\gamma. $
As $\beta ( (\underline{H_\gamma})^+ )= ( (\underline{H})_\gamma )^+$ by Lemma \ref{6thnov265},  the map $\Gamma(\omega_H) \circ \beta  $ is well-defined as a map from $(\underline{H_\gamma})^+$ to ${}^{\mathrm{co}(\Hg)}\Omega^1(\Hg).$

On the other hand, since  $(\Omega^1(H_\gamma), d_{H_\gamma})$ is a bicovariant differential calculus, we have the Maurer-Cartan form
     \[
       \omega _{H_\gamma} \colon \Hg^+ \to {}^{\mathrm{co}(\Hg)}\Omega^1(\Hg),
        \quad
         h \mapsto S_\g(\one{h}) \cdot_\g  d_{\Hg}(\two{h}).
     \]
We claim that
\begin{equation} \label{6thnov263}
        \Gamma(\omega_H) \circ \beta (h) = \omega_{H_\gamma} (h) ~ {\rm for} ~ {\rm all} ~ h \in \underline{\Hg^+}.
      \end{equation}
The lemma follows from the claim. 
Indeed, 
$$ I_{H_\gamma} = {\rm Ker} (\omega_{H_\gamma}) = {\rm Ker} (\Gamma(\omega_H) \circ \beta) = \beta^{-1} ({\rm Ker} (\Gamma (\omega_H) ) ) = \beta^{-1} (\Gamma (I_H) ).$$

Hence, we are left to prove \eqref{6thnov263}.  For $h \in \underline{\Hg^+},$ we compute
    \begin{align*}
     &\omega _{H_\gamma} (h)\\
     &= S_\g(\one{h}) \cdot_\g \dd_{\Hg}(\two{h})\\
     &= S(\two{h}) \cdot_\g \dd_H(\four{h}) u_\g( \one{h})
     \bar{u}_\g(\three{h}) ~ (~ {\rm by} ~ \eqref{7thsep263} ~) \\
     &=\g ( S(\four{h}) \ot h_{(6)}) S(\three{h})\cdot \dd_H((h_{(7)}) \gbar ( S(\two{h})\ot h_{(8)}) u_\g( \one{h}).
     \bar{u}_\g(h_{(5)}) ~ (~ {\rm by} ~ \eqref{7thsep264} ~)\\ 
     &= \g ( S(\four{h}) \ot h_{(6)}) \bar{u}_\g(h_{(5)}) S(\three{h})\cdot \dd_H((h_{(7)}) \gbar ( S(\two{h})\ot h_{(8)}) u_\g( \one{h})\\
     &=   \g ( S(\four{h}) \ot h_{(7)}) \overline{\gamma} ( S(h_{(5)}) \otimes h_{(6)})  S(\three{h})\cdot \dd_H((h_{(8)}) \gbar ( S(\two{h})\ot h_{(9)}) u_\g( \one{h}) ~ ({\rm by} ~ \eqref{7thsep262}) \\
      &= \epsilon (h_{(4)}) \epsilon (h_{(5)})  S(\three{h})\cdot \dd_H((h_{(6)}) \gbar ( S(\two{h})\ot h_{(7)}) u_\g( \one{h}) ~ ({\rm as} ~ \gamma \ast \overline{\gamma} = \epsilon \otimes \epsilon) \\
      &= S(\three{h})\cdot \dd_H(\four{h}) \gbar(S(\two{h}) \ot h_{(5)}) u_\g (\one{h})\\
      &= S(\three{h})\cdot \dd_H(\four{h}) u_\g ( \one{h})\gbar(S( h_{2})\ot h_{(5)})\\
            &= \omega_H(\three{h} )u_\g ( \one{h})\gbar(S( h_{2})\ot \four{h})\\
      &= \Gamma(\omega_H) \circ \beta ( h).
 \end{align*}
 This completes the proof. 
\end{proof}

The results Lemma \ref{na} along with Lemma \ref{6thnov265} and Lemma \ref{6thnov262} will help us to verify the first two conditions of Definition \ref{def:qpb-non-uni}. The third condition will follow from 
Proposition \ref{10thnov261}. In order to state and  prove this result, we need some more preparation.

\begin{lemma} \label{13thnov262}

The following  equality holds: 
\begin{equation} \label{13thnov261}
\varphi_{A,\underline{H}}^{-1}(\Gamma(A \otimes \underline{H}^+)) = A_\gamma \otimes (\underline{H})_\gamma^+.
\end{equation}
Moreover, there exists a unique  isomorphism 
 $({\overline{\varphi_{A,\underline{H}}}})^{-1}: \Gamma (A \otimes ({\underline{H}^+}/{I_H})) \rightarrow A_\gamma \otimes ( {(\underline{H})^+_\gamma}/{\Gamma(I_H)})
 $
 such that the following diagram is commutative:
 \begin{equation}\label{14thnov264}
\begin{tikzcd}
	{\Gamma(A\otimes (\underline{H})^+)} & {A_\gamma\otimes (\underline{H})_\gamma^+} \\
	{\Gamma( A \otimes ((\underline{H})^+/I_H))} & {A_\gamma\otimes ( ( \underline{H})^+_\gamma/\Gamma(I_H))}
	\arrow["{\varphi_{A, \underline{H}}^{-1}}", from=1-1, to=1-2]
	\arrow["{\Gamma( \id \otimes \pi_{I_H})}", from=1-1, to=2-1]
	\arrow["{\id \otimes \pi_{\Gamma(I_H)}}", from=1-2, to=2-2]
	\arrow["({\overline{\varphi_{A, \underline{H}}}})^{-1}", from=2-1, to=2-2]
\end{tikzcd}
\end{equation}
\end{lemma}
\begin{proof}
We begin by proving the equality \eqref{13thnov261}. If $a \otimes h \in \Gamma( A \otimes\underline{H}^+),$   then  
\begin{align*}
    ( \id \otimes \epsilon_{H_\gamma})\circ\varphi_{A, \underline{H}}^{-1}(a\otimes h) &= (\id \otimes \epsilon_{H_\gamma})(a_{(0)}\otimes h_{(2)})\gamma(a_{(1)}\otimes S(h_{(1)})h_{(3)})\\
    &=a_{(0)} \gamma(a_{(1)}\otimes S(h_{(1)})h_{(2)})\\
    &= a_{(0)}\gamma(a_{(1)} \otimes1)\epsilon(h)\\
    &= a \epsilon(h)\\
    &=0.
\end{align*}
Therefore $\varphi_{A, \underline{H}}^{-1}( \Gamma(A\otimes\underline{H}^+))\subseteq A_\gamma \otimes (\underline{H})_\gamma ^+.$ Similarly, one can show the reverse inclusion. 

To complete the proof, it only remains to show that 
\begin{equation}\label{3rddecsayan2}
 \varphi_{A, \underline{H}}^{-1}( \Gamma (A \otimes I_H))= A_\gamma \otimes \Gamma(I_H).   
\end{equation}
To this end, we will use the map $\omega_H$ introduced in \eqref{15thoct262}. Since $I_H$ is invariant under the coaction of  $\mathrm{Ad}_{R,H},$ we obtain  for $h\in I_H,$
\begin{equation} \label{27thnov261}
h_{(2)}\otimes S(h_{(1)})h_{(3)}\in I_H \otimes H.
\end{equation}
Now, for $a\otimes h \in \Gamma(A \otimes I_H),$ we get
\begin{align*}
    (\id \otimes\Gamma(\omega_H))\circ \varphi_{A, \underline{H}}^{-1}(a \otimes h) &=(\id \otimes\Gamma(\omega_H))(a_{(0)}\otimes h_{(2)})\gamma(a_{(1)}\otimes S(h_{(1)})h_{(2)})\\
    &= a_{(0)}\otimes\omega_{H}(h_{(2)})\gamma(a_{(1)}\otimes S(h_{(1)})h_{(3)})\\
    &= ({\rm id} \otimes {\rm id} \otimes \gamma ) (a_{(0)} \otimes \omega_H (a_{(2)}) \otimes a_{(1)} \otimes S (h_{(1)}) h_{(3)} )\\
    &=0
\end{align*}
by \eqref{27thnov261}.
Since $I_H = {\rm Ker} (\omega_H) $ (see \eqref{15thoct261}), this proves that 
 $\varphi_{A, \underline{H}}^{-1}( \Gamma(A\otimes I_H))\subseteq A_\gamma \otimes\Gamma( I_H)$. The other inclusion can be shown in a similar fashion. 
\end{proof}

In the next proposition, we will use the notations $\overline{\beta} $ and $ {\overline{\varphi_{A, H}}}$ introduced in Lemma \ref{6thnov262} and Lemma \ref{13thnov262} respectively. 

\begin{proposition} \label{10thnov261}
The following diagram is commutative:

\begin{equation}\label{12thnov264}
  \begin{tikzcd}[column sep=4em]
	{\Omega^1_u(A_\gamma)} && {A_\gamma \otimes ( \underline{(H_\gamma)}^+/I_{H_\gamma})} \\
	&& {A_\gamma \otimes (( \underline{H})_\gamma^+/ \Gamma(I_H))} \\
	{\Gamma(\Omega^1_u(A))} && {\Gamma(A \otimes (\underline{H}^+/I_H))}
	\arrow["{(\id~\otimes~ \pi_{I_{H_\gamma}})\circ \ver_{A_\gamma}}", from=1-1, to=1-3]
	\arrow["{\varphi_{A,A}}", from=1-1, to=3-1]
	\arrow["{\id \otimes \overline{\beta}^{-1}}"', from=2-3, to=1-3]
	\arrow["{\Gamma( (\id \otimes \pi_{I_H})\circ \ver_A)}"', from=3-1, to=3-3]
	\arrow["{(\overline{\varphi_{A, \underline{H}}})^{-1}}"', from=3-3, to=2-3]
\end{tikzcd}   
 \end{equation}
\end{proposition}
\begin{proof}
By the proof of \cite[Theorem 3.6]{TwistPAschieriMain}, it follows that 
   \begin{equation} \label{7thsep267}
     \begin{tikzcd} 
	{\Ag \ot  \Ag } 
	&&& {\Ag \ot \underline{\Hg}} \\
	&&& {\Ag \ot \underline{H}_\g} \\
	{(A\ot _B A)_\g} 
	&&& {(A\ot \underline{H})_\g }
	\arrow["\ver_{A_\gamma}", from=1-1, to=1-4]
	\arrow["\varphi_{A,A}", from=1-1, to=3-1]
	\arrow["\id \ot \beta^{-1}", from=2-4, to=1-4]
	\arrow["\varphi _{A, \ul{H}}^{-1}", from=3-4, to=2-4]
	\arrow["\Gamma(\ver_A)", from=3-1, to=3-4]
     \end{tikzcd}.
   \end{equation}
    
Moreover, since
 $\ver_A: A \otimes A \rightarrow A \otimes \underline{H} $ is a morphism in \(\qMod{}{}{H}{}\) (see Remark \ref{13thoct262}), we have a morphism
 $\Gamma (\ver_A): \Gamma(A \otimes A) \rightarrow \Gamma(A \otimes \underline{H}) $ in \(\qMod{}{}{H_\gamma}{}.\) 
By virtue of Remark \ref{3rddecsayan3} (a), we know that $\ver_{A_\gamma} (\Omega^1_u(A_\gamma)) \subseteq A_\gamma \otimes (\underline{H_\gamma})^+ $ and $\Gamma (\ver_A) (\Gamma (\Omega^1_u(A)) ) \subseteq \Gamma (A \otimes (\underline{H})^+). $

Then by using Lemma \ref{6thnov265} and \eqref{13thnov261},  it follows that the following diagram is commutative:

\begin{equation} \label{12thnov262}
\begin{tikzcd}
	{\Omega^1_u(A_\gamma)} && {A_\gamma \otimes \underline{(H_\gamma)}^+} \\
	&& {A_\gamma \otimes (\underline{H})_\gamma^+} \\
	{\Gamma(\Omega^1_u(A))} && {\Gamma(A\otimes \underline{H}^+)}
	\arrow["{\ver_{A_\gamma}}", from=1-1, to=1-3]
	\arrow["{\varphi_{A,A}}", from=1-1, to=3-1]
	\arrow["{\id ~\otimes~ \beta^{-1}}"', from=2-3, to=1-3]
	\arrow["{\Gamma(\ver_A)}"', from=3-1, to=3-3]
	\arrow["{\varphi_{A, \underline{H}}^{-1}}"', from=3-3, to=2-3]
\end{tikzcd}
\end{equation}

At this point, we note that by the definition of $\overline{\beta}$ (see Lemma \ref{6thnov262}) and $(\overline{\varphi_{A, \underline{H}}})^{-1}$ (see Lemma \ref{13thnov262}), the following diagram commutes:

    \begin{equation}\label{12thnov263}
\begin{tikzcd}[column sep=4em]
	{A_\gamma \otimes  \underline{(H_{\gamma})}^+} && {A_\gamma\otimes ( \underline{(H_\gamma)}^+/I_{H_\gamma})} \\
	{A_\gamma \otimes (\underline{H})_\gamma^+} && {A_\gamma\otimes ((\underline{H})_\gamma^+/\Gamma(I_H))} \\
	{\Gamma(A\otimes \underline{H}^+)} && {\Gamma(A \otimes (\underline{H}^+/I_H))}
	\arrow["{\id ~ \otimes ~ \pi_{I_{H_\gamma}}}", from=1-1, to=1-3]
	\arrow["{\id ~\otimes ~\beta^{-1}}"', from=2-1, to=1-1]
	\arrow["{\id ~\otimes ~\pi_{\Gamma(I_H)}}", from=2-1, to=2-3]
	\arrow["{\id ~\otimes~ \overline{\beta}^{-1}}"', from=2-3, to=1-3]
	\arrow["\varphi_{A, \underline{H}}^{-1}"', from=3-1, to=2-1]
	\arrow["{\Gamma(\id ~\otimes ~\pi_{I_{H}})}", from=3-1, to=3-3]
	\arrow["{(\overline{\varphi_{A, \underline{H}}})^{-1}}"', from=3-3, to=2-3]
\end{tikzcd}
 \end{equation}

 Thus, a combination of \eqref{12thnov262} and \eqref{12thnov263} yields the commutativity of \eqref{12thnov264}. 
\end{proof}

Now we are in position to state and prove the main theorem of this section.

\begin{theorem}
 \label{16sep263}
 Let $(A, B, H, N_A, I_H)$ is a quantum principal bundle and $\gamma$ be a $2$-cocycle on $H$. Then $(A_\gamma, B, H_\gamma, N_{A_\gamma}, I_{H_\gamma})$ is a quantum principal bundle,  where $N_{A_\gamma}$ and $I_{H_\gamma}$ are as above. 
\end{theorem}

\begin{proof}
Since $\ver_A$ is surjective, it follows that $\Gamma (\ver_A)$ is so. Therefore, the surjectivity of $\ver_{A_\gamma}$ follows from the commutativity of the diagram \eqref{7thsep267}.

For proving the containment   	$\ver_{A_\gamma} (N_{A_\g}) \subseteq \Ag \ot I_{\Hg},$ 
 we compute
	\begin{equation*}
	  \begin{aligned}
	     \ver_{A_\gamma}( N_{\Ag})
	      &= \ver_{A_\gamma} \left( \varphi_{A,A}^{-1}(\Gamma(N_A))\right) ~ ({\rm by} ~ {\rm Lemma} ~ \ref{na})\\
	      &= ( \id \ot \beta^{-1}) \circ \varphi_{A, \ul H}^{-1}  \circ \Gamma(\ver_A) ( \Gamma(N_A)) ~ ({\rm by} ~  \eqref{7thsep267})\\
	      &\subseteq ( \id \ot \beta^{-1})\circ \varphi_{A, \ul H}^{-1} \Gamma(A \ot I_H) ~ {\rm (} {\rm by} ~ \eqref{6thsep261}  {)}\\
        &=  ( \id \ot \beta^{-1}) (A_\gamma \otimes \Gamma(I_H)) ~~ ( \text{by}~ \eqref{3rddecsayan2})\\
        &= A_\gamma \otimes I_{H_\gamma}~~ (\text{by} \eqref{6thnov262}).
	  \end{aligned}
	\end{equation*}

   Therefore the canonical map $\chi_{A_\gamma}: \Omega^1(A_\gamma) \to A_\gamma \otimes (( \underline{H_\gamma})^+/I_{H_\gamma})$  given by 
   \begin{equation}\label{3rddecsayan4}
     \chi_{A_\gamma}( [\omega])= ( \id \otimes \pi_{I_{H_\gamma}})\circ \ver_{A_\gamma} (\omega), ~~~~ \omega \in \Omega^1_u(A_\gamma),  
   \end{equation}
   is well defined . So we are left to prove that   
      \({\rm Ker} (\chi_{A_\gamma})=  A_\gamma \cdot_\gamma \Omega^1(B) \cdot_\gamma A_\gamma.\) 

      To this end, we claim that the following equality holds:
   \begin{equation} \label{13thnov263}
   \chi_{A_\gamma}= ( \id \otimes \overline{\beta}^{-1}) \circ ( \overline{\varphi_{A, \underline{H}}})^{-1}\circ \Gamma(\chi_A)\circ \overline{\varphi_{A,A}}.
   \end{equation}
    Let us assume that \eqref{13thnov263} holds. Then   
  \begin{align*}
   {\rm Ker} (\chi_{A_\gamma}) =& {\rm Ker} (({\rm id} \otimes {\overline{\beta}}^{-1}) \circ (\overline{\varphi_{A, \underline{H}}})^{-1} \circ \Gamma (\chi_A) \circ \overline{\varphi_{A,A}})\\
       =& {\rm Ker} (\Gamma (\chi_A) \circ {\overline{\varphi_{A,A}}} ) ~ {\rm (} {\rm since} ~ ({\rm id} \otimes {\overline{\beta}}^{-1}) ~ {\rm and} ~ {\overline{\varphi_{A, \underline{H}}}} ~ {\rm are} ~ {\rm isomorphisms}   {\rm)}\\
       =& (\overline{\varphi_{A,A}})^{-1}({\rm Ker} (\Gamma (\chi_A) ) )  \\
       =&  (\overline{\varphi_{A,A}})^{-1} \Gamma ({\rm Ker} (\chi_A) )\\
       =& (\overline{\varphi_{A,A}})^{-1} \Gamma (A \Omega^1(B) A)\\
       =& A_\gamma \cdot_\gamma \Omega^1(B) \cdot_\gamma A_\gamma ~~ (\text{by}~\eqref{3rdnov262}).
  \end{align*}    

Thus, we are left to verify \eqref{13thnov263}. This easily follows from the commutativity of the diagram in \eqref{12thnov264}. Since we have already proved that $\ver_{A_\gamma} (N_{A_\gamma}) \subseteq A_\gamma \otimes I_{H_\gamma}, $ it follows that the map 
$ ({\rm id} \otimes \pi_{I_{H_\gamma}} \circ \ver_{A_\gamma}): \Omega^1_u(A_\gamma) \rightarrow A_\gamma \otimes {(\underline{H_\gamma})^+}/{I_{H_\gamma}} $ factors through the map 
$$\chi_{A_\gamma}: \Omega^1(A_\gamma) \rightarrow A_\gamma \otimes {(\underline{H_\gamma})^+}/{I_{H_\gamma}} .$$

Similarly, $\Gamma (({\rm id} \otimes \pi_{I_H} ) \circ \ver_A): \Gamma (\Omega^1_u(A)) \rightarrow \Gamma (A \otimes {H^+}/{I_H}) $ factors through the map 
$$ \Gamma (\chi_A): \Omega^1(A_\gamma) = {\Gamma(\Omega^1_u(A))}/{\Gamma(N_A)} \rightarrow \Gamma (A \otimes {H^+}/{I_H}). $$

These observations along with \eqref{14thnov262} and the commutativity of \eqref{12thnov264} proves the commutativity of  

\begin{equation*}\label{12thnov265}
\begin{tikzcd}
	{\Omega^1(A_\gamma)} && {A_\gamma \otimes (( \underline{H_\gamma})^+/I_{H_\gamma})} \\
	{\Gamma(\Omega^1_u(A))/ \Gamma(N_A)} && {A_\gamma\otimes ((\underline{H})_\gamma^+/ \Gamma(I_H))} \\
	{\Gamma(\Omega^1_u(A)/N_A)} && {\Gamma(A\otimes (\underline{H}^+/I_H))}.
	\arrow["{\chi_{A}}", from=1-1, to=1-3]
	\arrow["{\overline{\varphi}_{A,A}}", from=1-1, to=2-1]
	\arrow["{\rotatebox[origin=c]{90}{$\cong$}}", from=2-1, to=3-1]
	\arrow["{\id \otimes \overline{\beta}^{-1}}"', from=2-3, to=1-3]
	\arrow["{\Gamma(\chi_A)}"', from=3-1, to=3-3]
	\arrow["{\overline{\varphi}^{-1}_{A,\underline{H}}}"', from=3-3, to=2-3]
\end{tikzcd}
\end{equation*}

This proves \eqref{13thnov263} and hence completes the proof.  
\end{proof}

\begin{remark} \label{15thdec261}
For the case of quantum principal bundles for the universal calculus, Theorem \ref{16sep263} was already proved in \cite {TwistPAschieriMain}. Indeed, let $(A,B,H)$ be a quantum principal bundle for the universal calculus in the sense of Remark \ref{3rddecsayan3}. Then  Theorem \ref{fs} implies that $(A, B, H)$ is a Hopf-Galois extension. If $\gamma$ is a $2$-cocycle on $H,$ then  a combination of  Theorem \ref{corr:deform-HGE} and Theorem \ref{fs} shows that $(A_\gamma, B, H_\gamma )$ is again a quantum principal bundle for the universal calculus. 
\end{remark}

\subsection{Deformation of principal connections} \label{15thdec262}

 \begin{definition}
    \label{def:principal_conn} (\cite{qgpgauge}, \cite{hajacstrong})
 A principal  connection on a quantum principal bundle $(A, B, H, N_A, I_H)$ is a left $A$-linear and right $H$-covariant idempotent $\Pi : \Omega^1(A) \to \Omega^1(A)$ such that 
\begin{equation*}
    \mathrm{Ker}(\Pi)= A\Omega^1(B)A.
\end{equation*}
A principal connection $\Pi$ is said to be strong if
\begin{equation*}
    (\id- \Pi)(\mathrm{d}A)\subseteq \Omega^1(B)A.
\end{equation*}
  \end{definition}
  
If $(A, B, H, N_A, I_H)$ is a quantum principal bundle, then by virtue of Theorem \ref{16sep263}, $(A_\gamma, B, H_\gamma, N_{A_\gamma},I_{H_\gamma})$ is a quantum principal bundle. 
We show that (strong) principal connections on $(A,B,H, N_A, I_H)$ are in one to one correspondence with (strong) principal connections on $(A_\gamma, B, H_\gamma, N_{A_\gamma}, I_{H_\gamma}).$

\begin{theorem}
  \label{thc}
    Let \(\Pi\) be a principal connection on a quantum principal bundle
    $ (A, B, H, N_A, I_H)$ and \(\g\) be a \(2\)\nb-cocycle on \(H\). Let $\Gamma : \qMod{}{A}{H}{}\to \qMod{}{A_\gamma}{H_\gamma}{}$ denote the equivalence in \eqref{14thnov261}. Then \(\Pi_\g\) defined by 
    \begin{equation*}
        \Pi_\gamma: =\Gamma(\Pi): \Omega^1(A_\gamma) \to \Omega^1(A_\gamma)
    \end{equation*}
    is a principal connection on $( \Ag, B, \Hg, N_{A_\gamma}, I_{H_\gamma})$. Moreover, if $\Pi$ is a strong connection, then so is $\Pi_\gamma.$ 
\end{theorem}

\begin{proof} 
The fact that $\Pi_\gamma$ is an idempotent follows from the idempotence of $\Pi$ . Now $$\mathrm{Ker} ( \Pi_\gamma)= \mathrm{Ker} (\Gamma(\Pi))= \Gamma(\mathrm{Ker} (\Pi))=\Gamma ( A \Omega^1(B)A)=A_\gamma \cdot_\gamma \Omega^1(B) \cdot _\gamma A_\gamma.$$ This proves that $\Pi_\gamma$ is principal connection for  $(A_\gamma, B, H_\gamma, N_{A_\gamma}, I_{H_\gamma}).$

Now let us assume that $\Pi$ is a strong connection, i.e., $(\id -\Pi)\mathrm{d}(A)\subseteq \Omega^1(B)A$.

 Let $a\in A_\gamma$. Since $\mathrm{d}^\gamma(a)=\mathrm{d}(a)\in \Omega^1(A_\gamma),$ 
 $$(\mathrm{id}-\Pi_\gamma)\mathrm{d}^\gamma(a)= \Gamma(\id - \Pi) \mathrm{d}^\gamma(a)=\Gamma(\id -\Pi)\mathrm{d}(a).$$
 Since $\Pi$ is a strong connection, the strongness of $\Pi_\gamma$ follows from the observation that $\Omega^1(B)A$ coincides with $\Omega^1(B)\cdot_\gamma A_\gamma$ as a vector space.  
\end{proof}

For the case of a quantum principal bundle $(A,B,H)$ for the universal calculus (Remark \ref{3rddecsayan3}) , Theorem \ref{thc} follows from the proof of \cite[Corollary 3.9]{TwistPAschieriMain}. Indeed,   Theorem \ref{fs} implies that $(A, B, H)$ is a Hopf-Galois extension and therefore,  by the first assertion of \cite[Theorem 2.3]{dabrowskihajac},
the existence of a strong connection  on $(A,B,H)$ is equivalent to the existence of a left $B$-linear right $H$-covariant  splitting $s$ of the multiplication map $B \otimes A \rightarrow A. $ 

In the presence of  a $2$-cocycle and such a splitting $s,$ \cite[Corollary 3.9]{TwistPAschieriMain} constructs 
a left $B$-linear right $H_\gamma$-covariant  splitting $s_\gamma$ of the multiplication map $B \otimes A_\gamma \rightarrow A_\gamma .$ Since $(A_\gamma, B, H_\gamma)$ is a Hopf-Galois extension by Theorem \ref{corr:deform-HGE}, another application of 
\cite[Theorem 2.3]{dabrowskihajac} shows that $s_\gamma$ defines a strong connection. 

For further studies along these lines, we refer to \cite[Subsection 1.4]{zanchettin} and \cite[Appendix B]{pushforward}.

\section{Deformation under an external symmetry} \label{29thnov261}

In this section, we describe the cocycle deformation of a quantum principal bundle and connections thereof under external symmetries.  We will work in the framework of Subsection \ref{18thnov261}. 

Throughout this section, $K$ and $H$ will denote Hopf-algebras having commuting left and right coactions
$\rho: A \rightarrow K \otimes A $ and $\delta: A \rightarrow A \otimes H $ respectively  on $A$ making  $A$ into a $(K,H)$-bicomodule algebra (see Definition \ref{1stsep265}). The symbol $B$ will denote the coinvariant subalgebra $A^{{\rm co}(H)}.$ From  \cite[Proposition 3.12]{TwistPAschieriMain},
it follows that $B$ is a left $K$-subcomodule algebra, that is,
\begin{equation}\label{27thnovsayan1}
    \rho(B)\subseteq K \otimes B.
\end{equation}

Let us introduce the following definition for the sake of brevity.

\begin{definition} \label{11thdec261}
A Hopf-algebra $K$-is said to be an external symmetry of a quantum principal bundle   \((A, B, H, N_A, I_H)\) (see Definition \ref{def:qpb-non-uni})  if $A$ is a $(K,H)$-bicomodule algebra such that  the first order differential calculus $(\Omega^1(A), \mathrm{d})$  on \(A\)  is   left \(K\)\nb-covariant, i.e, the map $d: A \rightarrow \Omega^1(A)$ is left $K$-covariant and  
    $\rho^{\Omega^1_u(A)}(N_A)\subseteq K\ot N_A.$
\end{definition}

For the rest of this section,  we will assume that $K$ is an external symmetry of a quantum principal bundle  \((A, B, H, N_A, I_H).\)

Now suppose \(\s \colon K\ot K\to \C\) is a \(2\)\nb-cocycle on \(K\). Then we have the \(\s\)-twisted Hopf-algebra \(K_\s\) and a \((K_\s, H)\)-bicomodule algebra \({}_\s A\) with the multiplication defined in~\eqref{1stsep267}.   Contrary to the situation in Section \ref{sec:main}, the subalgebra $B$ of $A$  deforms to a $(K_\sigma, H)$-bicomodule algebra, to be denoted by ${}_\sigma B.$
Since the coactions $\delta$ and $\rho$ commute we have:
$$\sB ={}_\s(A^{ \mathrm{co}(H)})=(\sA)^{ \mathrm{co}(H)}.$$

We recall (cf. \eqref{3rdsep261}) that there is a monoidal equivalence 
\(\Sigma \colon \qMod{K}{A}{H}{A}\to \qMod{K_\sigma}{\sA}{H}{\sA}\) 
 with associated natural isomorphisms 
\begin{equation} \label{12thdec261}
    \natiso{V}{W}^{l} \colon {}_{\s}V \ot_{\sA} {}_{\s}W \to \Sigma(V\ot_A W), ~  
    v \ot_{\sA} w\mapsto  \s(\mone{v}\ot \mone{w}) \zero{v}\ot_A \zero{w}.
\end{equation}

For more details, we refer to \cite[Subsection 3.2]{TwistPAschieriMain}.

Note  that if $(A,B,H, N_A, I_H)$ is a quantum principal bundle as above, then the map 
$$\ver_A: A \otimes A \rightarrow A \otimes \underline{H} $$
is a morphism in $\qMod{K}{A}{H}{A},$ where the $A$-bimodule and the right $H$-comodule structures on $A \otimes \underline{H}$ are explained in Subsection \ref{3rddec262} and $\underline{H}$ is equipped with the trivial left coaction of $K.$ Therefore, we have a morphism 
$$\Sigma(\ver_A): \Sigma (A \otimes A) \rightarrow \Sigma (A \otimes \underline{H}) $$
in $\qMod{K_\sigma}{\sA}{H}{\sA}.$ On the other hand, we have the  map $\ver_{{}_\sigma A}$ associated to the right $H$-comodule algebra ${}_\sigma A$:
\begin{equation*}
     \ver_{{}_\s A}\vcentcolon \sA \ot \sA \to \sA \ot \ul H,
    \quad
    a\ot b \mapsto a\  {}_\sigma\!\cdot \zero{b}\ot \one{b} 
    =\s(\mone{a}\ot \mone{b})\zero{a}\zero{b}\ot \one{b}.
\end{equation*} 
The commutativity of the following diagram follows from   \cite[Theorem 3.15]{TwistPAschieriMain}:
    \begin{equation} \label{16sep264}
        \begin{tikzcd}
	{\sA \ot \sA } &&& {\sA \ot \ul{H}} \\
	{\Sigma(A\otimes  A)} &&& {\Sigma(A\otimes \underline{H}). }
	\arrow["{{\rm \ver_{{}_\s A}}}", from=1-1, to=1-4]
	\arrow["{\varphi_{A,A}^{l}}", from=1-1, to=2-1]
	\arrow["{\Sigma({\rm ver_A}})", from=2-1, to=2-4]
    \arrow["\varphi_{A,\ul{H}}^{l}", from=1-4, to=2-4]
   \end{tikzcd}  
   \end{equation} 
 We collect some results whose proofs follow exactly as before.

\begin{proposition}
 \begin{enumerate}
     \item Let $\Omega^1(\sA):= \Sigma (\Omega^1(A))$ and ${}^\sigma \dd:= \dd.$ Then $(\Omega^1(\sA), {}^\sigma \dd)$ is a left $K_\sigma$-covariant and right $H$-covariant first order differential calculus on $\sA.$

     \item The following equation holds:
    \begin{equation} \label{16sep261}
 N_{\sA}= ({\natiso{A}{A}^{l}})^{-1}(\Sigma(N_A)),
 \end{equation}
where $N_{{}_\sigma A}$ is the ${}_\sigma A$-sub bimodule of $\Omega^1_u({}_\sigma A)$ such that $\Omega^1({}_\sigma A)\cong \Omega^1_u({}_\sigma A)/ N_{{}_\sigma A}.$

 \item The isomorphism $\varphi^l_{A,A}: \Omega^1_u({}_\sigma A) \rightarrow \Sigma (\Omega^1_u(A))$  in the category $\qMod{K_\sigma}{\sA}{H}{\sA}$  induces an isomorphism 
    \[
       \overline{\natiso{A}{A}^{l}} 
       \vcentcolon 
       \Omega^1_u(\sA)/N_{\sA} \longrightarrow \Sigma( \Omega^1_u (A))/\Sigma (N_A)
    \]
which satisfies the following commutative diagram:
\begin{equation} \label{19thnov261}
\begin{tikzcd}
	{\Omega^1_u({}_\sigma A)} & {\Omega^1({}_\sigma A)} \\
	{\Sigma(\Omega^1_u(A))} & {\Sigma( \Omega^1_u(A))/ \Sigma(N_A)}
	\arrow[from=1-1, to=1-2]
	\arrow["{\varphi^l_{A, A}}", from=1-1, to=2-1]
	\arrow["{\overline{\varphi^l_{A,A}}}", from=1-2, to=2-2]
	\arrow[from=2-1, to=2-2]
\end{tikzcd}
    \end{equation}
 \item  The following equality holds: 
 \begin{equation}\label{1stdecsayan01}
     \varphi^l_{A, \underline{H}}( {}_\sigma A \otimes I_H)= \Sigma(A\ot I_H).
 \end{equation}
 Hence the isomorphism $\varphi^l_{A, \underline{H}}: {}_\sigma A \ot \underline{H}^+ \to \Sigma ( A\otimes \underline{H}^+)$ induces an isomorphism
 \begin{equation}\label{1stdecsayan2}
     \overline{\varphi^l_{A, \underline{H}}}: {}_\sigma A \otimes (\underline{H}^+/I_H)\to \Sigma( A \otimes (\underline{H}^+/I_H))
 \end{equation}
 which satisfies the following diagram
 \begin{equation}\label{1stdecsayan3}
\begin{tikzcd}[column sep=5em]
	{{}_\sigma A \otimes \underline{H}^+} & {{}_\sigma A \otimes ( \underline{H}^+/I_H)} \\
	{\Sigma( A \otimes \underline{H}^+)} & {\Sigma( A \otimes (\underline{H}^+/I_H))}
	\arrow["{\id \otimes \pi_{I_H}}", from=1-1, to=1-2]
	\arrow["{\varphi^l_{A, \underline{H}}}", from=1-1, to=2-1]
	\arrow["{\overline{\varphi^l_{A, \underline{H}}}}", from=1-2, to=2-2]
	\arrow["{\Sigma(\id \otimes \pi_{I_H})}", from=2-1, to=2-2]
\end{tikzcd}
 \end{equation}
 \end{enumerate}   
\end{proposition}
\begin{proof}
The first assertion is well-known and follows exactly as Theorem \ref{cd1} while \eqref{16sep261} follows along the lines of the proof of Lemma \ref{na}. The fact that $\varphi^l_{A,A}$ restricts to an isomorphism 
       $\Omega^1_u(\sA)/N_{\sA} \longrightarrow \Sigma( \Omega^1_u (A))/\Sigma (N_A)$ follows from similar arguments as in Remark \ref{11thdec262}. The isomorphism of $\overline{\natiso{A}{A}^{l}} $  follows from \eqref{16sep261}.  The commutativity of \eqref{19thnov261} follows from the definition. The equality \eqref{1stdecsayan2} follows from a computation similar to Lemma \ref{13thnov262} and once again the commutativity of \eqref{1stdecsayan3} follows from the definition.
\end{proof}

Now we are in the position to state and prove the main result of this section.

\begin{theorem}
 \label{16sep262}
Let $K$ be an external symmetry of a quantum principal bundle  \((A, B, H, N_A, I_H)\) and $\sigma$ be  a $2$-cocycle on  $K.$ Then the tuple $( {}_\sigma A, {}_\sigma B, H, N_{{}_\sigma A}, I_H)$ is a quantum principal bundle with respect to the right $H$-covariant differential calculus $(\Omega^1(\sA), {}^\sigma \dd)$ on $\sA$ and the bicovariant differential calculus $(\Omega^1(H), \dd_H).$
\end{theorem}
\begin{proof}
   Firstly, the surjectivity of $\ver_{{}_\sigma A}$ follows from \eqref{16sep264}. 
    Secondly,
    \begin{align*}
        \ver_{{}_\s A}(N_{\sA})
        &= ({\natiso{A}{\ul{H}}^{l}})^{-1} \Sigma(\ver_{A})\circ {\natiso{A}{A}^{l}}(N_{\sA}) \quad \text{ (by \eqref{16sep264})} \\
        &= ({\natiso{A}{\ul{H}}^{l}})^{-1}\Sigma(\ver_{A})(\Sigma(N_A)) \quad \text{ (by \eqref{16sep261})}\\
        &\subseteq ({\natiso{A}{\ul{H}}^{l}})^{-1}\Sigma(A\ot I_H) \\
    &= \sA \ot I_H~~ 
    \end{align*}
by  \eqref{1stdecsayan01}, and we have used the containment \eqref{6thsep261}.
    
    Therefore, the canonical map $\chi_{{}_\sigma A}: \Omega^1({}_\sigma A)\to {}_\sigma A \otimes ( \underline{H}^+/I_H)$ given by 
    \begin{equation}\label{1stdecsayan8}
        \chi_{{}_\sigma A}( [\omega])= ( \id \otimes \pi_{I_H)}\ver_{{}_\sigma A}(\omega), ~~~ \omega \in \Omega^1_u({}_\sigma A),
    \end{equation}
 is well defined. So we are left to   show that ${\rm Ker} ( \chi_{{}_\sigma A})= {}_\sigma A \cdot_\sigma \Omega^1({}_\sigma B)\cdot_\sigma {}_\sigma A.$ 
 To this end, we claim that the following equality holds:
 \begin{equation}\label{1stdecsayan6}
     \chi_{{}_\sigma A}= (\overline{\varphi^l_{A, \underline{ H}}})^{-1}\circ \Sigma(\chi_A)\circ \overline{\varphi^l_{A,A}}.
 \end{equation}
 Assuming \eqref{1stdecsayan6} we have
     \begin{align*}
        {\rm Ker}(\chi_{{}_\sigma A})
        &= {\rm Ker}\left( (\overline{{\natiso{A}{\ul{H}^+}^{l}}})^{-1} 
            \circ \Sigma(\chi_A)\circ \overline{{\natiso{A}{A}^{l}}}\right) \\
        &= {\rm Ker}\left( \Sigma(\chi_A)\circ \overline{{\natiso{A}{A}^{l}}}\right)\\
        &= ({\overline{{\natiso{A}{A}^{l}}}})^{-1}\left( {\rm Ker}(\Sigma(\chi_A)) \right)\\
        &= ({\overline{{\natiso{A}{A}^{l}}}})^{-1} \Sigma ({\rm Ker}(\chi_A)) \\
        &= ({\overline{{\natiso{A}{A}^{l}}}})^{-1} \Sigma (A\Omega^1(B)A).
    \end{align*}
    Now we show that  \((\overline{{\natiso{A}{A}^{l}}})^{-1} (\Sigma (A\Omega^1(B)A))=\sA\  {}_\sigma \!\!\cdot \Omega^1(\sB){}_\sigma \!\!\cdot\sA\).

So  let $a, a'\in {}_\sigma A$ and $\sum_i b^i \cdot_\sigma {}^\sigma \mathrm{d}(c^i)\in \Omega^1({}_\sigma B),$ for some $b^i, c^i \in {}_\sigma B.$ First note that  by virtue of \eqref{12thdec261},
\begin{eqnarray*} 
\overline{\varphi^l_{A,A}}( {}^\sigma \mathrm{d}(c^i)) &= [\varphi^l_{A,A}(\mathrm{d_u(c^i))}]=[\varphi^l_{A,A}(1\otimes c^i-c^i \otimes 1)]  \\
&= [1\otimes c^i -c^i \otimes 1]=[\mathrm{d}_u(c^i)]= \mathrm{d}(c^i). 
\end{eqnarray*}
Using this equation and \eqref{12thdec262}, we can write 
\begin{align*}
    &\overline{\varphi^l_{A,A}}( a\cdot_\sigma (\sum_i b^i \cdot_\sigma {}^\sigma\mathrm{d}(c^i))\cdot_\sigma a')\\
    &= \sum_i (a\cdot_\sigma b^i)\cdot_\sigma\overline{\varphi^l_{A,A}}({}^\sigma\mathrm{d}(c^i))\cdot_\sigma a'\\
    &=\sum_{i}\sigma( a_{(-1)}\otimes b^i_{(-1)}) (a_{(0)} b^i_{(0)}) \cdot_\sigma {} \mathrm{d}( c^i) \cdot_\sigma a'\\
    &=\sum_{i} \sigma ( a_{(-2)}\otimes b^i_{(-2)}) \sigma ( a_{(-1)}b^i_{(-1)}\otimes c^i_{(-1)}) (a_{(0)}b^i_{(0)}\mathrm{d}(c^i_{(0)}))\cdot_\sigma a'\\
    &= \sum_{i} \sigma ( a_{(-3)}\otimes b^i_{(-3)}) \sigma ( a_{(-2)}b^i_{(-2)}\otimes c^i_{(-2)}) \sigma(a_{(-1)}b^i_{(-1)}c^i_{(-1)}\otimes a'_{(-1)})a_{(0)}b^i_{(0)}\mathrm{d}(c^i_{(0)}) a'_{(0)}.
\end{align*}
So by \eqref{27thnovsayan1}, it follows that $\overline{\varphi ^l_{A,A}}(a\cdot_\sigma (\sum_i b^i \cdot_\sigma \mathrm{d}(c^i))\cdot_\sigma a')\in \Sigma (A \Omega^1(B)A). $\\
A similar computation shows that 
\begin{align*} 
(\overline{\varphi^l_{A,A}})^{-1}\bigg( a (\sum_{i} b^i\mathrm{d}(c^i))a'\bigg ) &=
 \sum \bar{\sigma}( a_{(-3)}b^i_{{(-3)}} c^i_{(-2)} \otimes a'_{(-1)}) \bar \sigma ( a_{(-2)}b^i_{(-2)}\otimes c^i_{(-1)})\\
 &\bar{\sigma}( a_{(-1)} \otimes b^i_{(-1)}) ~a_{(0)} \cdot_\sigma
 ( b^i_{{(0)}} \cdot_\sigma {}^\sigma\mathrm{d}(c^i_{(0)})\cdot_\sigma a'_{(0)},
\end{align*}
which yields that $( \overline{\varphi^l_{A,A}})^{-1}(\Sigma (A \Omega^1(B) A)) \subseteq {}_\sigma A \cdot_\sigma \Omega^1({}_\sigma B)\cdot _\sigma {}_\sigma A.$ Combining these, we have our required equality $ ( \overline{\varphi^l_{A,A}})^{-1}( \Sigma( A \Omega ^1(B) A)) = {}_\sigma A \cdot_\sigma \Omega^1({}_\sigma B)\cdot _\sigma {}_\sigma A.$

To complete the proof, we are required to prove the equality \eqref{1stdecsayan6}. Since $\underline{\ver}_A (\Omega^1_u(\sA)) \subseteq \sA \otimes {\underline{H}}^+ $ (see (a) of Remark \ref{3rddecsayan3}) and $\varphi^l_{A, A} :\Omega^1_u(\sA) \rightarrow \Sigma (\Omega^1_u(A)) $ is an isomorphism, a combination of   \eqref{16sep264} and \eqref{1stdecsayan3} gives  the following commutative diagram:
\begin{equation}\label{1stdecsayan7}
\begin{tikzcd}[column sep=4em]
	{\Omega^1_u({}_\sigma A)} && {{}_\sigma A \otimes ( \underline{H}^+/ I_H)} \\
	{\Sigma(\Omega^1_u(A))} && {\Sigma( A\otimes ( \underline{H}^+/ I_H))}
	\arrow["{(\id \otimes \pi_{I_H})\circ \ver_{{}_\sigma A}}", from=1-1, to=1-3]
	\arrow["{\varphi^l_{A,A}}", from=1-1, to=2-1]
	\arrow["{\overline{\varphi^l_{A, \underline{H}}}}", from=1-3, to=2-3]
	\arrow["{\Sigma ( (\id \otimes \pi_{I_H})\circ \ver_{A})}", from=2-1, to=2-3].
\end{tikzcd}
\end{equation}
Now, by using the definition of $\chi_{\sA}$ (see \eqref{1stdecsayan8}), $\chi_A$ and combining \eqref{19thnov261} with \eqref{1stdecsayan7}, we have the following commutative diagram
\begin{equation}\label{1stdecsayan9}
    \begin{tikzcd}
	{\Omega^1({}_\sigma A)} && {{}_\sigma A\otimes (\underline{H}^+/ I_H)} \\
	{\Sigma(\Omega^1_u(A))/ \Sigma(N_A)} \\
	{\Sigma( \Omega^1_u(A)/N_A)} && {\Sigma(A\otimes ( \underline{H}^+/I_H))}
	\arrow["{\chi_{{}_\sigma A}}", from=1-1, to=1-3]
	\arrow["{\overline{\varphi^l_{A,A}}}", from=1-1, to=2-1]
	\arrow["{\overline{\varphi^l_{A, \underline{H}}}}", from=1-3, to=3-3]
	\arrow["{\rotatebox[origin=c]{90}{$\cong$}}", from=2-1, to=3-1]
	\arrow["{\Sigma(\chi_A)}", from=3-1, to=3-3]
\end{tikzcd}
\end{equation}
and this completes the proof.
\end{proof}

We end this section by showing that  a $K$-covariant principal connection on a quantum principal bundle can be deformed.  We start with a principal connection $\Pi$ on $(A, B, H, N_A, I_H)$ (see Definition \ref{def:principal_conn}) which is left $K$-covariant and define 
\begin{equation}\label{28thnovsayan1}
    {}_\sigma \Pi := \Sigma(\Pi) : \Omega^1({}_\sigma A) \to \Omega^1({}_\sigma A),
\end{equation}
where $\Sigma :\qMod{K}{A}{H}{} \to  \qMod{K_\sigma}{{}_\sigma A}{H}{}$ is the categorical  equivalence in \eqref{3rddec261}.  By Theorem $\ref{16sep262}$, $({}_\sigma A, {}_\sigma B, H, N_{{}_\sigma A}, I_H)$ is a quantum principal bundle. We show that ${}_\sigma \Pi$ is a principal connection on $({}_\sigma A, {}_\sigma B, H, N_{{}_\sigma A}, I_H)$ . 

\begin{theorem}\label{28thnovsayan2}
    If $\Pi$ is a principal connection on $(A, B, H, N_A, I_H)$, which is left $K$-covariant,  then ${}_\sigma \Pi$, defined in \eqref{28thnovsayan1} is a left $K_\sigma$-covariant principal connection on the quantum principal bundle $({}_\sigma A, {}_\sigma B, H, N_{{}_\sigma A}, I_H).$  Moreover if $\Pi$ is a strong connection, then so is ${}_\sigma \Pi.$
\end{theorem}
\begin{proof}
    By functoriality, ${}_\sigma \Pi$ is a left ${}_\sigma A$-linear and right $H$ covariant idempotent on $\Omega^1({}_\sigma A).$ By definition, 
    $${\rm Ker} ( {}_\sigma \Pi)= {\rm Ker} ( \Sigma (\Pi))= \Sigma ({\rm Ker} (\Pi))= \Sigma ( A\Omega^1(B)A).$$ But by the same computation in the proof of Theorem \ref{16sep262}, it follows that $\Sigma( A\Omega^1(B) A)= {}_\sigma A \cdot _\sigma \Omega^1( {}_\sigma B)\cdot _\sigma {}_\sigma A.$  Therefore ${}_\sigma \Pi$ is indeed a principal connection on $({}_\sigma A, {}_\sigma B, H, N_{{}_\sigma A}, I_H)$ .

The proof of the second assertion follows exactly as in the proof of Theorem \ref{thc}. 
\end{proof}

\section{Deformation of  the covariant derivative on the associated bundle} \label{21stdec261}

Given a connection on a  classical principal bundle and a representation of its structure group, there is a well-known construction of a covariant derivative on the associated vector bundle. Under suitable assumptions, a similar result is true about strong connections on quantum principal bundles. The aim of this section is to investigate the behaviour of this covariant derivative under cocycle deformations.

Let us recall the definition of a connection on a bimodule.

\begin{definition}
Let $B$ be a unital algebra equipped with a first order  differential calculus $(\Omega^1(B), \dd).$ A (left) connection on a $B$-bimodule $\mathcal{E}$ is a $\mathbb{C}$-linear map $\nabla: \mathcal{E} \rightarrow \Omega^1(B) \otimes_B \mathcal{E} $ such that
$$ \nabla (b e) = b \nabla (e) + \dd b \otimes_B e $$
for all $b \in B$ and $e \in \mathcal{E}.$
\end{definition}

Throughout this section, we will be using the notion of Hopf-Galois extension (see Definition \ref{15thsep264}). For a Hopf-Galois extension $(A, B, H)$,  $\underline{\ver}_A: A \otimes_B A \rightarrow A \otimes H $ will stand for the bijection  defined in \eqref{3rdsep263}. 
In this case, one has  the translation map
\begin{equation} \label{13thdec261}
 \tau\colon H \rightarrow A \otimes_B A, ~   \tau (h) = (\underline{\ver}_A)^{-1} (1 \otimes h). 
 \end{equation}

\subsection{The existence of the covariant derivative}

Let us assume that $(A, B, H, N_A, I_H)$ is  a quantum principal bundle  such that $(A, B, H)$ is a Hopf-Galois extension and $\Omega^1(B)$ is projective as a right $B$-module. If $\Pi$ is a strong connection on $(A, B, H, N_A, I_H)$ and $V$ is a finite dimensional right $H$-comodule,  then it is well-known to the experts that one can construct a left connection $D_\Pi$ on the $B$-bimodule  $(A \otimes V)^{\mathrm{co}(H)}.$

Here, the $B$-bimodule structure on $(A \otimes V)^{\mathrm{co}(H)}$ is given by
$$ b (\sum_i a_i \otimes v_i) c = \sum_i b a_i c \otimes v_i $$
for all $b, c \in B$ and $\sum_i a_i \otimes v_i \in (A \otimes V)^{\mathrm{co}(H)}. $

Since we were unable to find a statement in the literature which fits our purpose, we provide a proof of this result (Theorem \ref{11thdecsayan6}) for the benefit of the reader. We do not claim any originality about the contents of this subsection. 

We begin with a couple of preparatory results. 

\begin{lemma}\label{11thdecsayan4}(\cite[page 251]{Hajac-Majid})
    If $(A, B, H, N_A, I_H)$ is  a quantum principal bundle  such that $(A, B, H)$ is a Hopf-Galois extension,  then $f : \Omega^1(B)A \to \Omega^1(B)\otimes_BA$ given by 
    \begin{equation}
        \label{11thdecsayan2}
        f= ( ~\cdot ~\otimes_B \id)\circ ( \id \otimes\tau)\delta^{\Omega^1(A)} 
    \end{equation}
  is a $B$-bilinear and right $H$-covariant isomorphism whose inverse  is the right multiplication map $\lhd : \Omega^1(B)\otimes _B A \to \Omega^1(B)A.$ 
  Here $\tau : H \to A \otimes_B A$ is the translation map defined in \eqref{13thdec261}.
\end{lemma}
\begin{proof}
    To begin with, we note that $ {\rm Ran} (f) \subseteq \Omega^1(A) \otimes_B A. $ 
  However, as shown in~\cite[pp.251]{Hajac-Majid},
  it is easy to see that
   \begin{equation} 
     \label{10thapril261}
  	f(\eta a) = \eta \otimes_B a 
   \end{equation}
  for all $\eta \in \Omega^1 (B), a \in A$.
  This shows that $ {\rm Ran} (f) \subseteq \Omega^1(B) \otimes_B A$. 
  Moreover, it immediately follows that $f$ is the inverse of $\lhd : \Omega^1(B) \otimes_B A \to \Omega^1(B)A$. 
  Finally, since $\lhd: \Omega^1(B)\otimes_B A \to \Omega^1(B)A$ is a $B$-bilinear right $H$-covariant map, 
  the same is true about $f$.
\end{proof}

The next two results are again known to the experts and the proofs are  non-universal versions of the proof of \cite[Proposition 3.26]{galoisprojectivity}.

\begin{lemma}\label{11thdecsayan3}
    Let $(A,B, H, N_A, I_H)$ be a quantum principal bundle such that $\Omega^1(B)$ is projective as a right $B$-module. If $V\in \qMod{}{}{H}{}$ is finite dimensional then 
    $$ ( \Omega^1(B)\otimes_B (A \otimes V))^{\mathrm{co}(H)}= \Omega^1(B) \otimes_B (A \otimes V)^{\mathrm{co}(H)}.$$
\end{lemma}
\begin{proof}
  If $\rho: A \otimes V \rightarrow A \otimes V \otimes H $ 
  denote the trivial coaction of $H$ on $A \otimes V,$ then observe that 
  \begin{equation} \label{12thdec263}
    (A \otimes V)^{{\rm co} (H)} = {\rm Ker} (\delta^{A \otimes V} - \rho ). 
  \end{equation}
  Thus, we have the following exact sequence of left $B$-modules:
  \[
     0 \longrightarrow (A \otimes V)^{{\rm co} (H)} 
     \longrightarrow 
     A \otimes V \longrightarrow A \otimes V \otimes H,
  \]
  where the first map is inclusion and the second  map is  $\delta^{A \otimes V} - \rho.$

  Since $\Omega^1(B)$ is projective as a right $B$-module, it  is flat as a right $B$-module and therefore, we have an exact sequence
  \begin{equation} \label{12thdec264}
    0 \longrightarrow \Omega^1(B) \otimes_B (A \otimes V)^{{\rm co} (H)} 
    \longrightarrow 
    \Omega^1(B) \otimes_B (A \otimes V) 
    \longrightarrow 
    \Omega^1(B) \otimes_B  (A \otimes V \otimes H),
  \end{equation} 
  where the second  map is  
  $ {\rm id}_{\Omega^1(B)} \otimes_B (\delta^{A \otimes V} - \rho).$

  Now, note that for $\eta \otimes_B X \in \Omega^1(B) \otimes_B A \otimes V,$ 
  \begin{eqnarray*}
	({\rm id}_{\Omega^1(B)} \otimes_B (\delta^{A \otimes V} - \rho)) (\eta \otimes_B X) 
	&=& \eta \otimes_B  (\delta^{A \otimes V} - \rho)) (X)\\
        &=& \eta \otimes_B \delta^{A \otimes V} (X) - \eta \otimes_B \rho (X)\\
        &=& \eta \otimes_B \delta^{A \otimes V} (X) - \eta \otimes_B X \otimes 1\\
        &=& \delta^{\Omega^1(B) \otimes_B (A \otimes V)} 
        	        (\eta \otimes_B X) - \eta \otimes_B X \otimes 1.
  \end{eqnarray*}
  Therefore, by the exactness of \eqref{12thdec264},
  \begin{eqnarray*}
	(\Omega^1(B) \otimes_B (A \otimes V))^{{\rm co} (H)} 
	&=& \{ Z \in \Omega^1(B) \otimes_B (A \otimes V)
		\colon
		 \delta^{\Omega^1(B) \otimes_B (A \otimes V)} (Z) - Z \otimes 1 = 0 \}\\
	&=& \{ Z \in \Omega^1(B) \otimes_B (A \otimes V)
		\colon
		 ({\rm id}_{\Omega^1(B)} \otimes_B (\delta^{A \otimes V} - \rho) ) (Z) = 0 \}\\
	&=& {\rm Ker} ( {\rm id}_{\Omega^1(B)} \otimes_B (\delta^{A \otimes V} - \rho))\\
	&=& \Omega^1(B) \otimes_B (A \otimes V)^{{\rm co} (H)}
  \end{eqnarray*}
  by \eqref{12thdec263}.
\end{proof}

\begin{theorem}\label{11thdecsayan6}
    Let $(A,B, H, N_A, I_H)$ be a quantum principal bundle such that $(A, B, H)$ is a Hopf-Galois extension and $\Omega^1(B)$ is projective as a right $B$-module. If $\Pi$ is a strong principal connection on $(A, B, H, N_A, I_H)$ and $V \in \qMod{}{}{H}{}$ is finite dimensional, then 
    \begin{equation*}
        \mathrm{D}_{\Pi}:= f(\id -\Pi)\dd \otimes \id : (A\otimes V)^{\mathrm{co}(H)}\to \Omega^1(B) \otimes _B ( A \otimes V)^{\mathrm{co}(H)}
    \end{equation*}
    is a left connection on $(A\otimes V)^{\mathrm{co}(H)}$, where $f$ is as in Lemma \ref{11thdecsayan4}.

    If in addition, $K$ is an external symmetry of $(A, B, H, N_A, I_H)$ in the sense of Definition \ref{11thdec261} and the strong connection $\Pi$ is left $K$-covariant, then the left connection $D_{\Pi}$ is also left $K$-covariant.
\end{theorem}
\begin{proof}
    Since $\Pi $ is a strong connection $(\id -\Pi)\dd (A) \subseteq \Omega^1(B)A$ and therefore $(f(\id -\Pi )\dd  \otimes \id )(A \otimes V) \subseteq \Omega^1(B)\otimes _B A \otimes V.$
Since all the maps in the composition $f (\id -\Pi)\dd$ are right $H$-covariant, the same is true about the map  $f (\id -\Pi)\dd \otimes\id$ and therefore 
$$ ( f (\id - \Pi )\dd \otimes \id )(( A \otimes V)^{\mathrm{co}(H)}) \subseteq ( \Omega^1(B) \otimes _B A\otimes V)^{\mathrm{co}(H)}.$$
By Lemma \ref{11thdecsayan3}, it follows that $\mathrm{D}_\Pi ( ( A \otimes V)^{\mathrm{co}(H)})\subseteq \Omega^1(B) \otimes _B ( A \otimes V)^{\mathrm{co}(H)}.$\\
Now to show that $\mathrm{D}_\Pi$ is a left  connection, let $b \in B $ and $\sum_i a_i \otimes v_i \in (A \otimes V)^{\mathrm{co}(H)}$ and we compute 
\begin{align*}
    & \mathrm{D}_\Pi \bigg ( b ( \sum_i a_i \otimes v_i)\bigg )\\
    &= \mathrm{D}_\Pi \bigg ( \sum_i ba_i \otimes v_i  \bigg )\\
    &= \sum_i f ( \id- \Pi) \dd (ba_i) \otimes v_i\\
    &= \sum_i f( \id - \Pi)( b \dd (a_i) \otimes v_i + \dd(b) a_i \otimes v_i )\\
    &= \sum_i b f(\id - \Pi)\dd (a_i) \otimes v_i + \sum_i f( \id -\Pi) ( \dd (b)a_i) \otimes v_i~~~ (\text{since} ~ f ~ \text{and}~ \Pi ~ \text{left B-linear})\\
    &= b \mathrm{D}_\Pi \bigg (\sum_i a_i \otimes v_i \bigg ) + \sum_i f ( \dd(b) a_i ) \otimes v_i  ~~ ( \text{since}~ \dd(b) a_i \in A \Omega^1(B)A=  {\rm Ker} (\Pi))\\
    &= b \mathrm{D}_{\Pi}\bigg ( \sum_i a_i \otimes v_i \bigg ) + \dd(b) \otimes_B (\sum_i a_i \ot\ v_i) 
\end{align*}
by \eqref{10thapril261}. This proves that $D_{\Pi}$ is a left connection. 

Finally, if $K$ is an external symmetry of $(A, B, H, N_A, I_H)$ and $\Pi$ is left $K$-covariant, then the maps $\text{id} - \Pi $ and $d$ are left $K$-covariant. Moreover, since $f$ is the inverse of the $K$-covariant map $\lhd,$ it is also $K$-covariant.   Therefore, the  second assertion follows directly from the formula of $D_\Pi.$
\end{proof}

Let us make the following observation.

\begin{remark} 
    If $\sum_i a_i \otimes v_i \in (A \otimes V)^{\mathrm{co}(H)}$ and $(\id- \Pi)\dd( a_i)=\sum_{j}\omega_{i,j}c_{i,j} \in \Omega^1(B)A,$  then by \eqref{10thapril261}, it follows that 
    \begin{equation} \label{14thdec261}
        \mathrm{D}_\Pi \bigg ( \sum_i a_i \otimes v_i \bigg )= \sum_{i,j}\omega_{i,j}\otimes _B (c_{i,j}\otimes v_i).
    \end{equation} 
\end{remark}

\subsection{On the cocycle deformation of the covariant derivative}
Under the hypotheses of Theorem \ref{11thdecsayan6}, let us assume further that $K$ is an external symmetry of $(A, B, H, N_A, I_H)$ in the sense of Definition \ref{11thdec261}, $\Pi$ is left $K$-covariant,  $V$ is a finite dimensional $(K,H)$-bicomodule and $\sigma$ is a $2$-cocycle on $K.$

Since we are working under the assumption that $(A,B,H)$ is a Hopf-Galois extension,   \cite[Corollary 3.16]{TwistPAschieriMain} implies that  $({}_\sigma A, {}_\sigma B, H)$ is a Hopf-Galois extension and therefore, by Lemma \ref{11thdecsayan4}, we have an isomorphism 
 \begin{equation}\label{12thdecsayandon2}
     {}_\sigma f : \Omega^1({}_\sigma B)\cdot_\sigma {}_\sigma A \to \Omega^1({}_\sigma B)\otimes _{{}_\sigma B}{}_\sigma A, ~ \eta \cdot_\sigma a \mapsto \eta \otimes_{{}_\sigma B} a.
 \end{equation}
Moreover, since $\Sigma: \qMod{}{}{}{B} \rightarrow \qMod{}{}{}{\sB} $ is a categorical equivalence, $\Omega^1(\sB) = \Sigma (\Omega^1(B)) $ is projective as a right $B$-module.
As $(\sA, \sB, H, N_{\sA}, I_H)$ is a quantum principal bundle (by Theorem \ref{16sep262})  equipped with the $K_\sigma$-covariant strong connection ${}_\sigma \Pi$ (see Theorem \ref{28thnovsayan2})
and $\Sigma(V)$ is a right $H$-comodule,  Theorem \ref{11thdecsayan6} yields a $K_\sigma$-covariant left connection 
\begin{equation} \label{14thdec263}
\mathrm{D}_{{}_\sigma \Pi}:= {}_\sigma f \circ (\id - {}_\sigma \Pi) ({}^\sigma d) \otimes \id
\end{equation}
on the $\sB$-bimodule $({}_\sigma A \otimes \Sigma(V))^{\mathrm{co}(H)}\in \qMod{K_\sigma}{{}_\sigma B}{}{{}_\sigma B}.$ 

On the other hand, since $\Pi$ is a $K$-covariant strong connection, Theorem 
 \ref{11thdecsayan6} yields a $K$-covariant left connection $D_\Pi$ on the object
$( A \otimes V)^{\mathrm{co}(H)}$ in $ \qMod{K}{B}{}{B}.$ Analogous to the case of \eqref{1stSep261}, we have a monoidal equivalence 
$ \Sigma: \qMod{K}{B}{}{B} \rightarrow \qMod{K_\sigma}{\sB}{}{\sB} $ which gives an object $\Sigma(( A \otimes V)^{\mathrm{co}(H)})$ in $\qMod{K_\sigma}{\sB}{}{\sB}.$

If  $\Sigma : \qMod{K}{}{}{} \to \qMod{K_\sigma}{}{}{}$ denotes the monoidal equivalence, then by \cite[Proposition 9.28]{BeggsMajid:Leabh}, we know that the map
\begin{equation} \label{14thdec262}
   {}_\sigma (D_{\Pi}) := (\varphi ^l _{\Omega^1(B),  ( A \otimes V)^{\mathrm{co}(H)} })^{-1} \circ \Sigma (D_\Pi) 
   \end{equation}
defines a $K_\sigma$-covariant left connection on $\Sigma(( A \otimes V)^{\mathrm{co}(H)}).$
  The next theorem shows how $\mathrm{D}_{{}_\sigma \Pi}$ and ${}_\sigma ( D_{\Pi})$ are related to each other.

 Also note that since $\varphi^l _{A, V}: {}_\sigma A \otimes \Sigma(V) \to \Sigma (A \otimes V)$ is an isomorphism in $\qMod{K_\sigma}{}{}{},$ it can be easily checked that
 $$(\varphi^l_{A, V}){}^{-1} (\Sigma ( ( A \otimes V)^{\mathrm{co}(H)}))= (\varphi^l_{A, V}){}^{-1} ((\Sigma ( A \otimes V))^{\mathrm{co}(H)})   =  ( {}_\sigma A \otimes \Sigma(V))^{\mathrm{co}(H)}.$$ 
  We will tacitly use this fact in the following theorem.

\begin{theorem} \label{21stdec262}
   Let $(A, B, H, N_A, I_H)$ be a quantum principal bundle with an external symmetry $K$ such that $(A,B,H)$ is a Hopf-Galois extension and $\Omega^1(B)$ is projective as a right $B$-module. Moreover, assume that  $V$ is a finite dimensional $(K,H)$-bicomodule  and  $\Pi$ is a left $K$-covariant strong principal connection on $(A, B, H, N_A, I_H).$ If $\sigma$ is a $2$-cocycle  on $K,$    
   then  the following diagram commutes 
    \begin{equation*}\label{11thdecsayan7}
\begin{tikzcd}[column sep=4em]
	{\Sigma(( A \otimes V)^{\mathrm{co}(H)})} & {\Omega^1({}_\sigma B)\otimes_{{}_\sigma B} \Sigma(( A \otimes V)^{\mathrm{co}(H)})} \\
	{( {}_\sigma A \otimes\Sigma(V))^{\mathrm{co}(H)}} & {\Omega^1({}_\sigma B)\otimes_{{}_\sigma B} ( {}_\sigma A \otimes\Sigma(V))^{\mathrm{co}(H)}}
	\arrow["{{}_\sigma(\mathrm{D}_\Pi)}", from=1-1, to=1-2]
	\arrow["{(\varphi^l_{A,V}){}^{-1}}", from=1-1, to=2-1]
	\arrow["{\id \otimes _{{}_\sigma B} (\varphi^l_{A,V}){}^{-1}}", from=1-2, to=2-2]
	\arrow["{\mathrm{D}_{{}_\sigma \Pi}}", from=2-1, to=2-2]
\end{tikzcd}
    \end{equation*}
in $\qMod{K_\sigma}{}{}{}.$
\end{theorem}
\begin{proof}
  Let us note that from \eqref{12thdec261}, we know that for objects $M, N$ in $\qMod{K}{B}{}{B},$ the map $\varphi^l_{M,N}$ is left $\sB$-linear. Therefore, the map  $\id \otimes _{{}_\sigma B} (\varphi^l_{A,V}){}^{-1}$ is well-defined.

Let $\sum_i a_i \otimes v_i \in \Sigma (( A \otimes V)^{\mathrm{co}(H)})$ with  
$ (\id -\Pi)\dd(a_i)=\sum_j \omega_{i,j}c_{i,j}\in \Omega^1(B).$ Therefore, by \eqref{14thdec261}, we have
    $\mathrm{D}_\Pi \bigg ( \sum_i a_i \otimes v_i \bigg )= \sum_{i,j }\omega_{i,j}\otimes _B c_{i,j}\otimes v_i$
and consequently, by \eqref{14thdec262},  
\begin{equation}\label{12thdecsayan1}
    {}_\sigma( \mathrm{D}_\Pi )\bigg ( \sum_i a_i \otimes v_i \bigg )= \sum_{i,j} \bar{\sigma}( \omega_{i,j(-1)}\otimes c_{i,j(-1)}v_{i(-1)}) ~ \omega_{i,j(0)}\otimes_{{}_\sigma B} c_{i,j(0)}\otimes v_{i(0)}.
\end{equation}

Let us observe that
\begin{equation}\label{12thdecsayandon1}
    a_{i(-1)}\otimes (\id-{}_\sigma \Pi )({}^\sigma \dd) (a_{i(0)})=\sum_j \omega_{i,j(-1)} c_{i,j(-1)} \otimes \omega_{i,j(0)}c_{i,j(0)}.
\end{equation}
Indeed, by the left $K$-covariance of the maps $\id - {}_\sigma \Pi$ and ${}^\sigma \dd,$ we obtain
\begin{align*}
 a_{i(-1)}\otimes (\id-{}_\sigma \Pi )({}^\sigma \dd) (a_{i(0)}) &= (\id \otimes (\id - {}_\sigma \Pi) {}^\sigma \dd ) {}^{\sA} \delta (a_i) = {}^{\Omega^1(\sA)} \delta ( \Sigma ((\id - \Pi) \dd) (a_i))\\
 &= {}^{\Omega^1(\sA)} \delta (\sum_j \omega_{i,j} c_{i,j}) = a_{i(-1)}\otimes (\id-{}_\sigma \Pi )({}^\sigma \dd) (a_{i(0)})\\ 
 &=\sum_j \omega_{i,j(-1)} c_{i,j(-1)} \otimes \omega_{i,j(0)}c_{i,j(0)}.
\end{align*}

Now we compute
\begin{align*}
    &\mathrm{D}_{{}_\sigma \Pi} \circ (\varphi^l_{A,V}){}^{-1}\bigg ( \sum_i a_i \otimes v_i\bigg)\\
    &= \mathrm{D}_{{}_\sigma \Pi}\bigg ( \sum_i \bar \sigma ( a_{i(-1)}\otimes v_{i(-1)}) a_{i(0)}\otimes v_{i(0)}\bigg )\\
    &= \sum_i \bar\sigma ( a_{i(-1)} \otimes v_{i(-1)}) ({}_\sigma f) (\id -{}_\sigma \Pi) ({}^\sigma \dd) (a_{i(0)}) \otimes v_{i(0)} ~ \text{(by \eqref{14thdec263})} \\
    &= \sum_{i,j} \bar \sigma ( \omega_{i,j(-1)}c_{i,j(-1)}\otimes v_{i(-1)}) ({}_\sigma f)( \omega_{i,j(0)}c_{i,j(0)})\otimes v_{i(0)}~~ ( \text{by}~ \eqref{12thdecsayandon1})\\
    &=\sum_{i,j}\bar\sigma ( \omega_{i,j(-2)}c_{i,j(-2)}\otimes v_{i(-1)}) \bar \sigma ( \omega_{i,j(-1)}\otimes c_{i,j(-1)}) ({}_\sigma f) ( \omega_{i,j(0)}\cdot_\sigma c_{i,j(0)}) \otimes v_{i(0)}\\
    &=\sum_{i,j}\bar\sigma ( \omega_{i,j(-2)}c_{i,j(-2)}\otimes v_{i(-1)}) \bar \sigma ( \omega_{i,j(-1)}\otimes c_{i,j(-1)})  \omega_{i,j(0)}\otimes_{{}_\sigma B} c_{i,j(0)} \otimes v_{i(0)}~~( \text{by}~ \eqref{12thdecsayandon2})\\
    &=\sum_{i,j} \bar{\sigma}( \omega_{i,j(-1)}\otimes c_{i,j(-2)}v_{i(-2)})\bar \sigma ( c_{i,j(-1)}\otimes v_{i(-1)}) ~ \omega_{i,j(0)}\otimes_{{}_\sigma B} c_{i,j(0)}\otimes v_{i(0)}
    ~ \text{(by Lemma \ref{lm})}\\
    &= ( \id \otimes_{\sB} (\varphi^l_{A,V}){}^{-1})\bigg( \sum_{i,j} \bar{\sigma}( \omega_{i,j(-1)}\otimes c_{i,j(-1)}v_{i(-1)} ) ~ \omega_{i,j(0)}\otimes_{{}_\sigma B} c_{i,j(0)}\otimes v_{i(0)}\bigg )\\
&= ( \id \otimes_{{}_\sigma B} (\varphi^l_{A, V}){}^{-1})\circ {}_\sigma (\mathrm{D}_\Pi)\bigg ( \sum_i a_i \ot\ v_i \bigg )
\end{align*}
by \eqref{12thdecsayan1}.
    This completes the proof.
\end{proof}

\vspace{0.5cm}
\subsection*{Acknowledgment}
 The authors would like to thank Suchetana Samadder for many useful discussions.
Bappa Ghosh is supported by Shyama Prasad Mukherjee Fellowship from CSIR, India. Atibur Rahaman is supported by the NBHM Post Doctoral Fellowship, NBHM, India. Sayan Shit is supported by a research fellowship from Indian Statistical Institute.

\bibliographystyle{amsalpha} 
\bibliography{references}

\end{document}

%% file: qmod.tex
\def\clap#1{\hbox to 0pt{\hss#1\hss}}
\def\mathllap{\mathpalette\mathllapinternal}

\def\mathllapinternal#1#2{%
	\llap{$\mathsurround=0pt#1{#2}$}}

\newsavebox\qModFirst
\newsavebox\qModSecond
\newcommand{\Mod}{\mathsf{Mod}}
\newcommand{\modz}[2]{
	\sbox{\qModFirst}{$#1$}
	\sbox{\qModSecond}{$#2$}
	\ifdim\wd\qModFirst>\wd\qModSecond
	{}^{\phantom{#1}\mathllap{#1}}_{\phantom{#1}\mathllap{#2}}%
	\else
	{}^{\phantom{#2}\mathllap{#1}}_{\phantom{#2}\mathllap{#2}}%
	\fi\mathsf{mod}_0}
\newcommand{\Modz}[2]{
	\sbox{\qModFirst}{$#1$}
	\sbox{\qModSecond}{$#2$}
	\ifdim\wd\qModFirst>\wd\qModSecond
	{}^{\phantom{#1}\mathllap{#1}}_{\phantom{#1}\mathllap{#2}}%
	\else
	{}^{\phantom{#2}\mathllap{#1}}_{\phantom{#2}\mathllap{#2}}%
	\fi\mathsf{Mod}_0}
\newcommand{\qMod}[4]{{%
		\sbox{\qModFirst}{$#1$}
		\sbox{\qModSecond}{$#2$}
		\ifdim\wd\qModFirst>\wd\qModSecond
		{}^{\phantom{#1}\mathllap{#1}}_{\phantom{#1}\mathllap{#2}}%
		\else
		{}^{\phantom{#2}\mathllap{#1}}_{\phantom{#2}\mathllap{#2}}%
		\fi
		\Mod^{#3}_{#4}}}

\newcommand{\qmod}[4]{{%
		\sbox{\qModFirst}{$#1$}
		\sbox{\qModSecond}{$#2$}
		\ifdim\wd\qModFirst>\wd\qModSecond
		{}^{\phantom{#1}\mathllap{#1}}_{\phantom{#1}\mathllap{#2}}%
		\else
		{}^{\phantom{#2}\mathllap{#1}}_{\phantom{#2}\mathllap{#2}}%
		\fi
		\mathsf{mod}^{#3}_{#4}}}

%% file: preamble1.tex
\usepackage[top=0.9in, bottom=0.9in, left=0.95in, right=0.95in]{geometry}
\usepackage{amsmath, amssymb, amsthm} 
\usepackage[utf8]{inputenc}
\usepackage[T1]{fontenc}
\usepackage{mathtools}
\usepackage{mathrsfs} 
\usepackage{xfrac} 
\usepackage{array}
\usepackage{verbatim}
\usepackage{graphicx}
\usepackage{enumerate}

\usepackage{hyperref}
\hypersetup{
	pdftitle={\pdfTitle},
	pdfauthor={\pdfAuthor},
	pdfsubject={\pdfSubject},
	pdfcreationdate={\pdfCreationDate},
	pdfcreator={\pdfCreator},
	pdfkeywords={\pdfKeywords},
	colorlinks=\pdfColorLink,
	linkcolor={\pdfLinkColor},
	urlcolor=\pdfUrlColor,
	citecolor=\pdfCiteColor,
	pdfpagemode=UseOutlines,
}
\usepackage{tikz-cd} 
\usepackage{lipsum}
\usetikzlibrary{matrix,arrows}
\usepackage[english]{babel}
\usepackage{lmodern}
\usepackage{xcolor}

\theoremstyle{plain}
\newtheorem{theorem}{Theorem}[section]
\newtheorem{proposition}[theorem]{Proposition}
\newtheorem{lemma}[theorem]{Lemma}
\newtheorem{corollary}[theorem]{Corollary}

\theoremstyle{plain}
\newtheorem{definition}[theorem]{Definition}
\newtheorem{example}[theorem]{Example}

\theoremstyle{plain}
\newtheorem{remark}[theorem]{Remark}

\numberwithin{equation}{section}

\newtheoremstyle{ser}
{8pt}
{8pt}
{\it}
{}
{\sf}
{:}
{6mm}
{}

\theoremstyle{ser}

\newtheoremstyle{serr}
{8pt}
{8pt}
{\normalfont}
{}
{\sf}
{.}
{6mm}
{}

\theoremstyle{serr}

\theoremstyle{ser}

\theoremstyle{ser}

\definecolor{indraRed}{rgb}{0.593, 0.183, 0.183}
\definecolor{indraPink}{rgb}{0.858, 0.188, 0.478}
\definecolor{indraBlue}{rgb}{0, 0.199, 0.398}
\definecolor{madridBlue}{rgb}{0.199, 0.199, 0.695}
\definecolor{metropolisThemeColor}{rgb}{0.105, 0.214, 0.234}
\definecolor{metropolisBarColor}{rgb}{0.984, 0.0.515, 0.015}
\definecolor{UBCblue}{rgb}{0.04706, 0.13725, 0.26667} 
\definecolor{UBCgrey}{rgb}{0.3686, 0.5255, 0.6235} 

\makeatletter
\def\mathcolor#1#{\@mathcolor{#1}}
\def\@mathcolor#1#2#3{%
	\protect\leavevmode
	\begingroup
	\color#1{#2}#3%
	\endgroup
}
\makeatother

\newcommand{\C}{\mathbb{C}}

\newcommand{\dd}{\mathop{}\!\mathrm{d}} 

\newcommand*{\defeq}{\mathrel{\vcentcolon=}}

\newcommand*{\nb}{\nobreakdash}
\newcommand*{\Comult}[1][]{\Delta_{#1}}

\newcommand*{\s}{\sigma}
\newcommand*{\g}{\gamma}
\newcommand*{\gbar}{\bar{\gamma}}

\newcommand*{\mtg}{\cdot_{\g}}

\newcommand*{\Hg}{H_{\g}}

\newcommand*{\Ag}{A_{\g}}

\newcommand*{\sB}{{}_{\s}B}
\newcommand*{\sA}{{}_{\s}A}

\newcommand{\natiso}[2]{\varphi_{#1,#2}}
\newcommand{\sw}[1]{{#1}_{\scriptscriptstyle{(1)}}\ot {#1}_{\scriptscriptstyle{(2)}}}

\newcommand*{\Ad}{\textup{Ad}}
\newcommand*{\ver}{\textup{ver}}
\newcommand{\ul}{\underline}
